\documentclass[11pt]{article}
\usepackage[a4paper,margin=27mm]{geometry}
\usepackage[T1]{fontenc}
\usepackage{lmodern,amsmath,amssymb,amsthm,mathtools,microtype}
\usepackage[colorlinks=true,linkcolor=blue,urlcolor=blue,citecolor=blue]{hyperref}
\usepackage{enumitem}
\setlist{itemsep=3pt,topsep=5pt}
\newcommand{\Q}{\mathbb Q}
\newcommand{\C}{\mathbb C}
\newcommand{\Z}{\mathbb Z}
\newcommand{\F}{\mathbb F}

\newcommand{\HH}{\mathbb H}
\newcommand{\Res}{\operatorname{Res}}
\newcommand{\ord}{\operatorname{ord}}
\newcommand{\tr}{\mathsf{T}}
\newcommand{\Span}{\operatorname{span}}
\newcommand{\Div}{\operatorname{Div}}
\newcommand{\pp}{\operatorname{pp}}
\newcommand{\vol}{\operatorname{vol}}

\newcommand{\den}{\operatorname{den}}
\newcommand{\Fp}{\mathbb F_p}
\newcommand{\lcmop}{\operatorname{lcm}}

\newtheorem{theorem}{Theorem}
\newtheorem{lemma}[theorem]{Lemma}
\newtheorem{proposition}[theorem]{Proposition}
\newtheorem{corollary}[theorem]{Corollary}

\theoremstyle{definition}
\newtheorem{definition}{Definition}[section]

\makeatother
\title{Arithmetic applications of second-order cusp forms}
\author{Nikolaos Diamantis\\
University of Nottingham \\
Nottingham, NG9 1HB \\
United Kingdom \\
Email: nikolaos.diamantis@nottingham.ac.uk}

\date{}
\begin{document}
\maketitle
 \begin{abstract}
We study arithmetic aspects of second-order cusp forms. We construct a second-order cusp form with rational coefficients given by a previously studied sequence of arithmetic significance. We give an explicit rational structure for the space of second-order cusp forms. We also prove a second moment result for a specific sequence and a uniform sharpness result for a local coefficient valuation bound arising in quadratic Chabauty.
\end{abstract}

\section{Introduction}
Since their inception \cite{KZ, CDO}, second-order modular forms have been studied mostly from the perspective of analytic number theory, e.g. \cite{PR, PR2018, D, D1}. Their arithmetic aspects,
by contrast, have received relatively little attention
and are the subject of the present note.

A central theme of this work is that the rational
structure of second-order modular forms allows for arithmetic information not apparent from their analytic construction. In particular, it enables us to construct rational bases and to investigate the occurrence of primes in the
denominators of Fourier and local expansion
coefficients.

The basic definitions will be given in the next section but, to describe our main results, we recall here that the distinctive feature of a holomorphic second-order modular form $f$ of weight $k\in\mathbb Z$ for a finite-index subgroup $\Gamma$ of $\mathrm{SL}_2(\mathbb Z)$ is the
transformation property
\begin{equation}
    \label{transfIntro} f(\gamma z) (cz+d)^{-k}-f(z) \in M_k(\Gamma), \, \, \, \text{for all $\gamma=\left (\begin{matrix} * & * \\ c & d \end{matrix}\right ) \in \Gamma$,}
\end{equation}
where $M_k(\Gamma)$ is the space of classical modular forms of weight $k.$ Further, for $\gamma$ parabolic, the LHS of \eqref{transfIntro} vanishes. Second-order modular forms have moderate growth at the
cusps. When they vanish at all cusps, they are called
\emph{second-order cusp forms}.

We begin by constructing examples of second-order
modular forms whose Fourier coefficients at infinity
are given by previously studied rational sequences
of arithmetic interest \cite{MO, C, AM, BMO}. The elements of these sequences are special values of the symmetrised shifted convolution Dirichlet series associated in \cite{MO} to classical cusp forms $f, g$ of the same weight and with real Fourier coefficients:
\begin{equation}\label{DdefIntro}
 \widehat D_{f, g}(h;s)=\sum_{n\ge1}a_f(n+h)a_g(n)
                 \bigl(n^{-s}-(n+h)^{-s}\bigr),
\end{equation}
where $a_f(n), a_g(n)$ are the Fourier coefficients of $f, g$. We show the following.
\begin{theorem}
    \label{exampleQIntro} Let $f(z)=\eta(3z)^2\eta(9z)^2$, where $\eta$ is the Dedekind eta function. 
    For $m=3$ and $6$, the function given by
    \begin{equation*}
  \sum_{\substack{h\ge1\\h\equiv m\,(9)}} \frac{\widehat D_{f, f}(h;1)}{4 \pi \|f\|^2_{\Gamma_0(27)}} q^h
\end{equation*}
is a weight $2$ second-order cusp form for a subgroup of $\Gamma_0(81)$ (see \eqref{K_}) with rational Fourier coefficients at infinity. 
\end{theorem}
The significance of these examples is that, by Corollary \ref{nontriv},  they cannot be expressed as linear combinations of classical modular forms and functions
\begin{equation}\label{trivial}
2 \pi i f(z)\int_\infty^z g(w)\,dw,
 \quad \text{for $f$ (resp. $g$) ordinary cusp forms of weight $k$ (resp. $2$)}.
\end{equation}
Although products of the form \eqref{trivial}
can immediately give second-order cusp forms with rational Fourier coefficients, their construction uses only ordinary cusp forms and their Eichler integrals. For this reason, we will refer to second-order cusp forms lying outside the space generated by these products and
ordinary cusp forms as \emph{non-trivial}. 

The second-order transformation properties of the function in Theorem \ref{exampleQIntro} enable us to establish the following mean-square asymptotic for the associated
shifted convolution values.
\begin{corollary}
    \label{sqmean} For $f(z)=\eta(3z)^2\eta(9z)^2$, we have the following 
    for $m=3$ or $6$.
    \[
 \sum_{\substack{h\le X\\h\equiv m\,(9)}}
 \frac{|\widehat D_{f, f}(h;1)|^2}{h^2}
 \sim\frac{8\pi^2 \|f\|_{\Gamma_0(27)}^4}{27}(\log X)^2.
\]
\end{corollary}

Motivated by the above explicit construction of non-trivial second-order cusp forms with rational Fourier coefficients, we next investigate the rational structure of the space of second-order cusp forms. The rationality of Fourier coefficients of higher-order
modular forms has also been studied in \cite[Theorem~1]{MR}, where it is shown that the coefficients of an individual
form span a finite-dimensional vector space over $\mathbb Q$. Here we address the rational structure of the space itself by explicitly constructing a basis whose elements have rational Fourier coefficients.
The actual results are Theorems \ref{highbasis} and \ref{weighttwo} but they can be summarised as follows.
\begin{theorem}\label{rationalbasisIntro}
For every even \(k\ge2\), there is an explicit \(\mathbb Q\)-basis of the space of second-order cusp forms for $\Gamma_0(N)$ with rational Fourier coefficients at infinity, which is also a \(\mathbb C\)-basis of the full space of second-order cusp forms.
\end{theorem}

An interesting feature of the construction is that it is built on modular objects that are not even of moderate growth, namely \emph{weakly holomorphic cusp forms}. The connection between second-order modular forms and exponentially growing forms is known since the work \cite{BK} where second-order cusp forms are embedded into a space of mixed mock modular forms. In our construction, weakly holomorphic forms allow
us to go beyond functions of the type \eqref{trivial} to obtain a rational basis of the full space of second-order cusp forms.

As an application of this rational structure, we obtain a result about denominators of Fourier coefficients of second-order cusp forms, similar in flavour to a Clausen-von Staudt result. In contrast to ordinary cusp forms on congruence
subgroups, genuine second-order cusp forms with
rational Fourier coefficients have unbounded
denominators. However, for a class of second-order cusp forms, we can bound the range within which we can find the first Fourier coefficient with denominator divisible by a given prime $p.$ A summary of part of the result (Theorem \ref{thm:full}) is
\begin{theorem}\label{vSIntrod} Suppose that the genus of $\Gamma_0(N)$ is not $0$. Let $F$ be a second-order cusp form for $\Gamma_0(N)$  with rational Fourier coefficients which is ``fully decomposable'' (in a sense to be made precise in Theorem \ref{thm:full}). Then there is an explicit $B_F \in \mathbb N$ such that, for all but finitely many primes $p$, the first index $n_p$ for which $p\mid\den(a_F(n_p))$ belongs to $[p+1, p+B_F]$ and satisfies $p || \den(a_F(n_p)).$ Moreover $\log(\operatorname{lcm}_{1\le n\le X}
                \den(a_F(n))) \sim X$.
\end{theorem}
This result can be placed in the context of earlier
work on the arithmetic of denominators of Fourier
coefficients and, more broadly, of results of
Clausen-von Staudt type, e.g. \cite{Ka}, \cite{Vi}, \cite{FM}, \cite{Beu}.
Our result can also be viewed as a quantitative refinement,
in the particular setting of second-order modular forms
(which can be realised as components of vector-valued
modular forms; see \cite[Proposition~4.15]{MR}),
of the unbounded denominators theorem of Calegari,
Dimitrov and Tang \cite[Theorem~7.3.3]{CDT}. 
In particular, our theorem rules out the possibility that the denominators of the Fourier coefficients of fully decomposable forms are supported on a finite set of primes. In fact, their Fourier coefficients
cannot be $p$-integral for infinitely many primes $p$. 
This is related to the questions on \(p\)-adic boundedness raised in \cite[Section 7.4.1]{CDT}, although our conclusion concerns the occurrence of prime denominators rather than unbounded valuations at a fixed prime.


Using Theorem \ref{vSIntrod} (or Theorem \ref{thm:full}), we deduce the following arithmetic result concerning the shifted convolution values appearing in Theorem \ref{exampleQIntro}.
\begin{proposition}
    \label{DhatIntro} Let \(f(z)=\eta(3z)^2\eta(9z)^2\). For every prime $p \equiv 2 \mod 3$ large enough, the smallest $n$ for which $p$ divides the denominator of $$S_n:=\frac{\widehat D_{f, f}(n; 1)}{4 \pi \|f \|^2_{\Gamma_0(27)}}$$ is $n_p=p+1$. We then have $p || \den \left ( S_{p+1} \right ).$
\end{proposition}
Together with Corollary \ref{sqmean}, this illustrates
how the second-order modular interpretation of the
generating functions yields both asymptotic and
arithmetic information about shifted convolution
values, complementing earlier investigations in
\cite{MO, AM, BMO, B}.

Finally, a more involved analogue of Theorem \ref{vSIntrod} pertaining to \emph{meromorphic} second-order modular forms (Theorem \ref{thm:local}) provides new arithmetic information about expressions
arising in the quadratic Chabauty method for
determining rational points on algebraic curves. In \cite{BDMTV}, the authors
consider expressions of the form
\begin{equation}
\label{Cfr}
 \boldsymbol{\omega}^{\mathsf T}Z
 \int\boldsymbol{\omega},
\end{equation}
where $\boldsymbol{\omega}$ is a vector of differentials representing a basis of de Rham cohomology and $Z$ is a matrix associated with
an algebraic correspondence. Bounds for the $p$-adic valuations of the coefficients of local expansions of such expressions play a significant role in controlling the loss of precision in the computation
of local $p$-adic heights (see \cite[Section 4.2.2, (4.19)]{BDMTV}).

In Theorem \ref{thm:local}, we show that expressions of the form \eqref{Cfr} are naturally
related to meromorphic second-order modular forms
and use this connection to establish results on the
occurrence of primes in the denominators of their
local expansion coefficients. While the bounds in \cite{BDMTV} control the degree to which the coefficients fail to be $p$-integral, our result shows that, under a suitable independence hypothesis, this failure necessarily occurs for every sufficiently large prime $p$, and locates its first occurrence within a bounded distance of $p$. The resulting bounds are uniform in terms of the expansion centre away from the reduced pole divisor and of the choice of integral local parameter.

We illustrate our
result with the genus $2$ modular curve $X_0^+(107)$ studied in
\cite[Example~5.3]{BDMTV}. This is the content of Corollary \ref{cor:107}
a special case of which is the following
\begin{corollary}
\label{cor:107Intro}
Let $X/\mathbb Q$ be the modular curve with model
\begin{equation}\label{eq:107Intro}
 y^2=-3x^6-4x^5-2x^4+2x^3+5x^2+2x+1.
\end{equation}
Let $\boldsymbol{\omega}$ and $Z$ be as in
\cite[Example~5.3]{BDMTV}, and write
\[
 \boldsymbol{\omega}^{\mathsf T}Z
 \int_{(0,-1)}^{(x,y)}\boldsymbol{\omega}
 =\left(\sum_{n\ge1}a_nx^n\right)dx
\]
for the local expansion at $(0,-1)$.
Then $a_n\in\mathbb Q$ and, for all but finitely many $p$, the $p$-valuation of $a_n$ is at least $-\lfloor\log_p n\rfloor$ ($n \ge 1$).
Moreover, the first $n$ for which the denominator of $a_n$ is divisible by $p$ belongs to $[p, p+B]$, for a $B$ depending only on pole orders of $\boldsymbol{\omega}$. For this $n$ we have $p || \den(a_n)$. Thus this valuation bound is attained at an index in
$[p,p+B]\subset[p,p^2)$.
\end{corollary}
The result proves uniform attainment of the logarithmic valuation bound of \cite{BDMTV} for the specified inner-integral term, at an index within a bounded distance of \(p\), for primes large enough.

The structure of the paper is as follows. In the next section we outline the definitions and the notation we will need in the sequel. In Section \ref{ex} we construct the second-order cusp form with rational coefficients associated with shifted convolutions and prove the moment results that will imply Corollary \ref{sqmean}. The explicit rational bases for the space of second-order cusp forms are constructed in Section \ref{basis}. In the remainder of the paper, we study divisibility properties of denominators of rational Fourier coefficients of second-order cusp forms. We first establish a Mittag-Leffler-type result (Lemma \ref{lem:principalparts}) and a non-vanishing result (Lemma \ref{lem:nonvanishing}) which will be pivotal for the main theorems of Section \ref{Den}. Then, in subsection \ref{sec:vS} we show the full version of Theorem \ref{vSIntrod} (Theorem \ref{thm:full}) which will allow us to establish the application about the denominators of the values of normalised shifted convolutions (Proposition \ref{DhatIntro}). In the final subsection \ref{sharp}, we prove the divisibility result (Theorem \ref{thm:local}) that will allow us to prove the uniform sharpness result (Corollary \ref{cor:107Intro}).

{\bf Acknowledgements and LLM disclosure.} I thank C. O'Sullivan for providing me with the slides of \cite{O} and for allowing me to refer to them here. I also thank the organisers of the study group ``The Kim-Chabauty method'' which prompted the review of \cite[Section 4.2.2]{BDMTV} and ultimately led to
Corollary \ref{cor:107} and, more generally,
Theorem \ref{thm:local}. The function that is the subject of Theorem \ref{exampleQIntro} was discovered in collaboration with ChatGPT 6.2 Astra. The same model was used for assistance with some of the geometric background needed in Section \ref{Den}, with exposition and literature searches. I
take full responsibility for the final text and its mathematical content.

\section{General definitions}
Except for Section \ref{sharp}, $\Gamma$ denotes a congruence subgroup of $\mathrm{SL}_2(\Z)$ with a cusp at $\infty$ of width $1$. Further, let $X=X_\Gamma$ denote the connected smooth projective
modular curve of genus $g\ge1$ associated with $\Gamma$,
and assume that $X$ is defined over $\mathbb Q$. If $\Gamma=\Gamma_0(N),$ $N \ge 1$, we write $X_0(N)$. Then the cusp is always $\mathbb Q$-rational and the usual $q=e^{2\pi iz}$ is a local parameter over $\Q$.

For $k \in 2\mathbb Z$, we consider the action of $\mathrm{SL}_2(\mathbb R)$ on the space of smooth functions $g$ on the upper half-plane $\mathbb H$ given by 
\[
 (g|_k \delta)(z)=(cz+d)^{-k}g\left(\frac{az+b}{cz+d}\right), \qquad \text{for $\delta \in\mathrm{SL}_2(\mathbb R)$}
\]
We extend the action linearly to group algebras. 

As usual, we denote the spaces of usual modular (resp. cusp) forms of weight $k$ for $\Gamma$ by $M_{k}(\Gamma)$ (resp. $S_{k}(\Gamma)$).

With this notation, we recall the definition of second-order modular form (see, e.g. \cite[Definition~II]{CDO}.)

\begin{definition}\label{2ndordform}
A holomorphic second-order modular form of weight $k \in 2 \mathbb N$ for $\Gamma$ is a holomorphic function $f$ on $\mathbb H$ satisfying
$f|_{k}(\pi-1)=0$ for parabolic $\pi\in\Gamma$,
 \begin{equation}
     \label{transf}
 f|_{k}(\gamma-1) \in M_k(\Gamma)
 \quad(\gamma \in\Gamma)
 \end{equation}
such that $f$ has at most polynomial growth at the cusps. 
We denote the space of such forms by $M_{k}^{(2)}(\Gamma)$, or, if $\Gamma=\Gamma_0(N)$, by $M_{k}^{(2)}(N)$. If $f \in M_{k}^{(2)}(\Gamma)$ satisfies $ f|_{k}(\gamma-1) \in S_k(\Gamma)
 $ and $f$ decays exponentially at the cusps, then $f$ is called a second-order cusp form. Their space is denoted by $S_{k}^{(2)}(\Gamma)$.
\end{definition}
With the invariance at parabolics, each $f \in M_{k}^{(2)}(\Gamma)$ has a Fourier expansion at $\infty$:
$$f(z)=\sum_{n \ge 0} a_f(n) q^n \qquad \text{where} \, \, q=e^{2 \pi i z}.$$
We set $M^{(2)}_{k,\Q}=M_k^{(2)}\cap\Q[[q]],$ $S^{(2)}_{k,\Q}(\Gamma)=S_k^{(2)}(\Gamma)\cap\Q[[q]]$ etc.

If $\omega$ is a differential of the second kind on $X$
and, with respect to a local parameter $t$ at $Q$, is
locally expressed as $\omega=e(t)dt$, where
\[
 e(t)=\sum_{\substack{n\ge -M\\ n\ne -1}}a_n t^n
\]
for some $M\ge0$, we set
\[
 I(\omega;t)=I(e;t):=
 \sum_{\substack{n\ge -M\\ n\ne -1}}
 \frac{a_n}{n+1}t^{n+1}.
\]
Thus, $I(\omega;t)$ is the local primitive of $\omega$
with zero constant coefficient.

Set $V=\vol(\Gamma\backslash\HH)$. For $g_1, g_2 \in M_k(\Gamma)$ with $g_1$ or $g_2$ cuspidal, let the Petersson product be
\[
 \langle g_1,g_2\rangle_{\Gamma}
 =\int_{\Gamma\backslash\HH}g_1(z)\overline{g_2(z)}y^k\,\frac{dx\,dy}{y^2}.
\]
We set $\|g\|_\Gamma=\langle g, g\rangle_\Gamma^{\frac{1}{2}}$. For $h \in S_2(\Gamma)$, we consider the modular symbol of $h$ normalised as
\[
 \ell_h(\gamma)=\int_z^{\gamma z}h(w)\,dw
\]
for any $z \in \mathbb H$ or a cusp. It is independent of $z$. 

We will now recall an inner product on $S^{(2)}_k(\Gamma)/S_k(\Gamma)$ defined in \cite[Section 2.1]{DD}. Fix an orthonormal basis $h_1,\ldots,h_g$ of $S_2(\Gamma)$ for the Petersson product, and abbreviate $\ell_i=\ell_{h_i}$. For $F, G \in S_k^{(2)}(\Gamma)$ there are $F_i^\pm,G_i^\pm\in S_k(\Gamma)$ such that
\begin{equation}\label{Fdef}
 F|_k(\gamma-1)=\sum_i(F_i^+\ell_i(\gamma)+F_i^-\overline{\ell_i(\gamma)}),\qquad
 G|_k(\gamma-1)=\sum_i(G_i^+\ell_i(\gamma)+G_i^-\overline{\ell_i(\gamma)}).
\end{equation}
Let $[F], [G]$ be the images of $F, G$ in $S^{(2)}_k(\Gamma)/S_k(\Gamma)$ under the natural projection. Then
\begin{equation}\label{DD}
 \langle[F],[G]\rangle_{\Gamma}
 :=\frac1{V^2}\sum_i\bigl(
 \langle F_i^+,G_i^+\rangle
 +\langle F_i^-,G_i^-\rangle\bigr).
\end{equation}
We will distinguish the notation of the inner product on $S^{(2)}_k(\Gamma)/S_k(\Gamma)$ from that on $S_k(\Gamma)$ by the square brackets used in the former.

As mentioned in \cite{DD}, this is essentially the same inner product as an alternative one defined by Imamoglu and O'Sullivan \cite{I, O}. This is made precise in the following rephrasing of \cite[Theorem 4]{O} whose proof we sketch here because it has not appeared in print elsewhere.
\begin{proposition}\label{DDIO}
For $F,G\in S_k^{(2)}(\Gamma)$, the integral
\[
 R_{F,G}(s)=\int_0^\infty\int_0^1
 F(x+iy)\overline{G(x+iy)}y^{k+s-2}\,dx\,dy
\]
is absolutely convergent for real $s>1$, has a meromorphic continuation
near $s=1$ with a pole of order at most two, and satisfies
\begin{equation}\label{IOinn}
 \lim_{s \to 1+}(s-1)^2R_{F,G}(s)
       =4\langle[F],[G]\rangle_{\Gamma}.
\end{equation}
\end{proposition}
\emph{Remark.} Imamoglu-O'Sullivan's version of the inner product is, up to normalisation, the left-hand side of \eqref{IOinn}.
\begin{proof}
Upon unfolding, we obtain, with \(d\mu=dx\,dy/y^2\),
\[
 \int_{\Gamma \backslash \mathbb H}y^k
 \sum_{\gamma\in\Gamma_\infty\backslash\Gamma}
 (F|_k\gamma)(z)\overline{(G|_k\gamma)(z)}
 \operatorname{Im}(\gamma z)^s\,d\mu(z)=R_{F,G}(s).
\]
Absolute convergence of the integral for $s>1$ follows from
\eqref{Fdef}, the estimates in
\cite[Proposition~3.3]{JO}, and the exponential
decay of the cusp forms at all cusps.
For a map $\alpha: \Gamma \to \C$ invariant under left
multiplication by the stabiliser $\Gamma_\infty$ of infinity, set
\[
 E_\alpha(z,s)=\sum_{\gamma\in\Gamma_\infty\backslash\Gamma}
        \alpha(\gamma)\operatorname{Im}(\gamma z)^s,
 \qquad \text{and $E=E_1$}
\] whenever the series converges. 
With \eqref{Fdef}, we obtain
\begin{align*}
 R_{F,G}(s)&=\int_{\Gamma \backslash \mathbb H}y^k\Bigl\{F\overline G E
 +\overline G\sum_i(F_i^+E_{\ell_i}+F_i^-E_{\overline{\ell_i}})+F\sum_j(\overline{G_j^+}E_{\overline{\ell_j}}
                  +\overline{G_j^-}E_{\ell_j})\\
 &+\sum_{i,j}\bigl(
 F_i^+\overline{G_j^+}E_{\ell_i\overline{\ell_j}}
 +F_i^+\overline{G_j^-}E_{\ell_i\ell_j}+F_i^-\overline{G_j^+}E_{\overline{\ell_i}\overline{\ell_j}}
 +F_i^-\overline{G_j^-}E_{\overline{\ell_i}\ell_j}
 \bigr)\Bigr\}\,d\mu(z).
\end{align*}
We can now compute the LHS of \eqref{IOinn} as the coefficient $a_{R_{F, G}}(-2)$ of $(s-1)^{-2}$ in the Laurent expansion of $R_{F, G}$. The series $E$, $E_{\ell_i}$ and $E_{\overline{\ell_i}}$
have poles of order at most one at $s=1$, while the
doubly twisted Eisenstein series have poles of order
at most two. By the cases $n=1,2$ of
\cite[Theorem~2.15]{PR}, and, for several inequivalent
cusps, by
\cite[Proposition~4.7, Theorem~4.8 and (2.15)]{PR2018},
with polarization, we have
\begin{equation}
 a_{E_{\ell_h\overline{\ell_g}}}(-2)=\frac4{V^2}\langle h,g\rangle_{\Gamma},\qquad \text{and 
 $a_{E_{\ell_h\ell_g}}(-2)=0.$}\label{res2}
\end{equation}
Then, orthonormality and \eqref{res2} imply $
 a_{E_{\ell_i\overline{\ell_j}}}(-2)=a_{E_{\overline{\ell_i}\ell_j}}(-2) =\frac4{V^2}\delta_{ij}$. The corresponding coefficients of the remaining Eisenstein series are $0$.
The bounds in
\cite[Th.~6.5, Cor.~6.6]{JO}, together with
the exponential decay of the cusp forms,
justify the meromorphic continuation of the integral
near $s=1$ and the integration of its Laurent coefficients.
Hence, $a_{R_{F,G}}(-2)$ equals
\begin{align*}
\frac4{V^2}\sum_i\int_{\Gamma \backslash \mathbb H}
 (F_i^+\overline{G_i^+}+F_i^-\overline{G_i^-})y^k\,d\mu=\frac4{V^2}\sum_i\bigl(
 \langle F_i^+,G_i^+\rangle_\Gamma
 +\langle F_i^-,G_i^-\rangle_{\Gamma}\bigr)
 =4\langle[F],[G]\rangle_{\Gamma}.
\end{align*}
\end{proof}

\section[A second-order form with rational Fourier coefficients]{A second-order cusp form with rational Fourier coefficients.}\label{ex}
In \cite{MO}, symmetrised shifted convolution Dirichlet series associated to pairs of cusp forms were defined, and generating functions of certain special values were studied. It was shown that these generating functions can be expressed in terms of weakly holomorphic quasimodular forms and mixed mock modular forms. Based on this work, in \cite{AM} a formula for this generating function is provided  in a special case. We will interpret this formula in terms of second-order forms and we will obtain information about the second moment of the shifted convolution values.

For $f, g  \in S_k(N)$ with real Fourier coefficients at infinity and $h \in \mathbb N$, set, initially in a right half-plane,
\begin{equation}\label{Ddef}
 \widehat D_{f, g}(h;s)=\sum_{n\ge1}a_f(n+h)a_g(n)
                 \bigl(n^{-s}-(n+h)^{-s}\bigr).
\end{equation}
This is a special case of the shifted convolution
Dirichlet series defined and studied in \cite{MO}. They further define the generating function
$$L_{f, g}(z)=\sum_{h=1}^{\infty} \widehat D_{f, g}(h; k-1) q^h.$$

We will now concentrate on the case $f(z)=g(z)=\eta(3z)^2\eta(9z)^2$, that is the normalized newform of weight $2$ for $\Gamma_0(27)$. 
We consider the explicit isomorphism
between 
$X_0(27)$ and $E: y^2+9y=x^3-27$
given in \cite[Section 2.5]{DV} by
\[
x(z)=\frac{\eta(9z)^4}{\eta(3z)\eta(27z)^3},
\qquad
y(z)=\frac{\eta(3z)^3}{\eta(27z)^3}.
\]
There is a $c \in \mathbb C$ such that for the invariant differential of $E$, we have $dx/(2y+9)=cf(q)dq/q.$ Since $x(z)=q^{-2}+O(q)$ and
$y(z)=q^{-3}+O(1)$ and $f(z)=q+O(q^4)$, we deduce that $c=-1$. Thus the period lattice of $E$ is $$\Lambda=
\left\{
2\pi i \ell_f(\gamma);
\gamma\in\Gamma_0(27)
\right\}.
$$
Now consider the Weierstrass $\zeta$-function of $E$ denoted by $\zeta_\Lambda(z)$. It satisfies 
\begin{equation}\label{qperiod}
\zeta_\Lambda(z+\lambda)-\zeta_\Lambda(z)=\kappa_{\Lambda}(\lambda), \qquad \text{for $z \in \mathbb C, \lambda \in \Lambda.$}
\end{equation}
Since $\Lambda$ has rank two over \(\mathbb Z\), the additive map $\kappa_{\Lambda}$ extends uniquely to an \(\mathbb R\)-linear map \(\mathbb C\to\mathbb C\). Hence, there are $a, b \in \mathbb C$ such that $\kappa_{\Lambda}(\lambda)
=a\lambda+b\overline\lambda$. To compute $a, b$ we recall that $\kappa_{c \Lambda}(c \lambda)=c^{-1}\kappa_{\Lambda}(\lambda)$. If $c$ is a third-root of unity, then
\((x, y)\to(cx,y)\) is an automorphism of $E$ and hence \(c\Lambda=\Lambda\). Thus $\kappa_{\Lambda}(c \lambda)=c^{-1}\kappa_{\Lambda}(\lambda)$ and substituting the above explicit formula for $\kappa_{\Lambda}(\lambda)$ we deduce $\kappa_{\Lambda}(\lambda)=b\bar \lambda.$ If \(\lambda_1,\lambda_2\) form a positively oriented lattice basis, then the Legendre identity $\kappa_\Lambda(\lambda_1)\lambda_2
-\kappa_\Lambda(\lambda_2)\lambda_1
=2\pi i$ gives 
\begin{equation}\label{b}
b=\frac{2 \pi i}{\overline{\lambda_1}\lambda_2-\overline{\lambda_2}\lambda_1}=\frac{\pi }{\text{Im}(\overline{\lambda_1}\lambda_2)}=\frac{\pi}{\text{Area}(\Lambda)}=\frac{1}{4 \pi \|f\|^2_{\Gamma_0(27)}}.
\end{equation}
With this notation, set
\begin{equation}\label{H}
 u_f(z):=2\pi i\int_{i\infty}^z f(w)\,dw
     =\sum_{n\ge1}\frac{a_f(n)}nq^n, \quad \text{and} \, \, \, E(z):=\zeta_\Lambda(u_f(z)).
\end{equation}
Since $u_f(\gamma z)=u_f(z)+2 \pi i \ell_f(\gamma)$, we have, with \eqref{qperiod} and \eqref{b},
\begin{equation}\label{quasi}
 E(\gamma z)-E(z)=\frac{1}{ 2 i\|f\|^2_{\Gamma_0(27)}}\,\overline{\ell_f(\gamma)}
\end{equation}
In \cite[Theorem 1.2]{AM}, it is shown that 
\begin{equation}
    \label{AM}
\frac{1}{4 \pi \|f\|^2_{\Gamma_0(27)}} \sum_{h\ge1} \widehat D_{f, f}(h;1) q^h=B(z)-
	\frac{9E_2(27z)-E_2(9z)}{8},
\end{equation}
where
\begin{equation}\label{B}
E_2(z)=1-24\sum_{n\ge1}\sigma_1(n)q^n
 \qquad \text{and} \, \, \, B(z):=f(z)E(z).
\end{equation}
(Note that there is a typo in the sign of the equation of \cite[Theorem 1.2]{AM}).

The function $B$ satisfies \eqref{transf} in $\Gamma_0(27)$, is invariant under the parabolic elements and has constant $\delta_{\mathfrak a \, \infty}$ at each cusp $\mathfrak a$. Hence it belongs to $M^{(2)}_2(27)$. 

Based on this we will construct a second-order cusp form with rational Fourier coefficients at infinity. We first introduce a sieving process which we will use later too. 
Let $M\ge1$ and $r \in \{0, \dots, M-1\}$. For $F(z)=\sum_{n\ge0}a_F(n)q^n$ set
\begin{equation}\label{proj}
 \mathcal S_{M,r}F
 =\frac1M\sum_{j=0}^{M-1}\zeta_M^{-rj}\,F|_kA_j
 =\sum_{\substack{n\ge0\\
 n\equiv r\pmod M}}a_F(n)q^n.
\end{equation}
where
$A_j=\begin{pmatrix}1&j/M\\0&1\end{pmatrix}$,
and $\zeta_M=\exp(2\pi i/M)$. We also consider the congruence subgroup 
$$K_\Gamma:=\mathrm{SL}_2(\Z)\cap\bigcap_j A_j^{-1}\Gamma A_j.$$
We abbreviate $K=K_\Gamma$ whenever the underlying
group $\Gamma$ is clear from the context.

\begin{theorem}\label{exampleQ}
    \label{example} For $m=3, 6$, $\mathcal S_{9, m}B$ is a second-order cusp form of weight $2$ for 
    \begin{equation}\label{K_}
\left\{\begin{pmatrix}a&b\\c&d\end{pmatrix}\in\Gamma_0(81):
           a\equiv d\equiv\pm1\pmod9\right\}.
\end{equation} It has rational Fourier coefficients at infinity.
\end{theorem}
\begin{proof}
Set $K=K_{\Gamma_0(27)}$ and fix $m\in\{3,6\}$.
For $\gamma\in K$, $A_j\gamma A_j^{-1} \in \Gamma$ and thus $B|_2A_j$ are annihilated by $(\gamma_1-1)(\gamma_2-1)$ ($\gamma_i \in K$). Further, $\mathcal S_{9, m}B$ is invariant under parabolic elements of $K$ because conjugation preserves parabolicity. 
To show that $\mathcal S_{9, m}B$ vanishes at all cusps we separate cases: If the cusp is $\infty$ or $a/c$ with $27|c$, then $A_j(a/c)$ is equivalent to $\infty$ in $\Gamma_0(27)$ and hence the constant term of the expansion of each $B|_2A_j$ at that cusp is $1$. 
Thus the constant term of $\mathcal S_{9, m}B$ is $\frac19\sum_{j=0}^8 \zeta_9^{-mj}$ which vanishes for $m=3, 6$. 
If the cusp is $a/c$ with $27 \nmid c$, then it is easy to see that
$A_j(a/c)$ is not equivalent to $\infty$ in $\Gamma_0(27)$ and, since $B$ vanishes at all cusps other than $\infty$, we deduce the vanishing at $a/c$ for $\mathcal{S}_{9, m}B$.

The explicit expression of $A_j^{-1}\gamma A_j$ ($\gamma \in \Gamma_0(27)$) implies that $K=K_{\Gamma_0(27)}$ equals \eqref{K_}.

To show that $\mathcal S_{9, m}B$ has rational Fourier coefficients, we note that, by \eqref{AM}, 
\begin{equation}
    \label{coeffform}
 (\mathcal S_{9, m}B)(z)=\sum_{\substack{h\ge1\\h\equiv m\,(9)}} a_B(h)q^h
 = \sum_{\substack{h\ge1\\h\equiv m\,(9)}} \frac{\widehat D_{f, f}(h;1)}{4 \pi \|f\|^2_{\Gamma_0(27)}} q^h
\end{equation}
because only powers of $q^9$ appear in the expansion of $9E_2(27z)-E_2(9z)$ at infinity.

To show that \(\frac{\widehat D_{f, f}(h;1)}{4 \pi \|f\|^2_{\Gamma_0(27)}} \in \mathbb Q\) we use \cite[Theorem 1]{C}, cited in \cite[Lemma 3.7]{AM} asserting that \(q \frac{d}{dq} E=-\frac{\eta(3z)\eta(9z)^6}{\eta(27z)^3}
\in\mathbb Z((q))\). Since the constant term of the expansion of \(E\) is zero, \(E\in\mathbb Q((q))\). Further \(f(z), 9E_2(27z)-E_2(9z) \in \mathbb Z[[q]]\) and hence \eqref{AM} implies the claim.
\end{proof}

\subsection{The general asymptotic Parseval theorem}
To prove Corollary \ref{sqmean} about the second moment of the shifted convolution values we will first prove some general asymptotic results.
\begin{theorem}\label{main} For $F, G\in S^{(2)}_k(\Gamma)$ we have
\begin{equation}\label{mixed}
 \lim_{X\to\infty}\frac{1}{(\log X)^2}
  \sum_{n\le X}\frac{a_F(n)\overline{a_G(n)}}{n^k}
 =\frac{2(4\pi)^k}{\Gamma(k)}\langle[F],[G]\rangle_{\Gamma}.
\end{equation}
In particular,
\begin{equation}\label{crit}
 F\in S_k(\Gamma)\ \Longleftrightarrow\
 \sum_{n\le X}|a_F(n)|^2/n^k=o((\log X)^2).
\end{equation}
\end{theorem}
\begin{proof} We first show \eqref{mixed} for $F=G$. With the Fourier expansion of $F$ and Parseval, we obtain
\begin{equation}\label{mellin}
 R_{F, F}(1+t)=
  \sum_{n\ge1}|a_F(n)|^2 \int_0^{\infty}e^{-4 \pi n y}y^{k+t-1}dy=\frac{\Gamma(k+t)}{(4\pi)^{k+t}}
  \sum_{n\ge1}\frac{|a_F(n)|^2}{n^{k+t}},
\end{equation}
for $t>0$. Therefore, by Proposition~\ref{DDIO} we have
\[
 \sum_{n\ge1}\frac{|a_F(n)|^2}{n^{k+t}}
 \sim\frac{4(4\pi)^k}{\Gamma(k)}\|[F]\|_{\Gamma}^2t^{-2}
 \qquad(t \to 0+)
\]
when $[F]\ne0$. The Tauberian theorem
\cite[Theorem 4.17]{dSG}, applied to the nonnegative coefficients
$|a_F(n)|^2/n^k$, gives \eqref{mixed} in the case $[F]=[G] \neq 0$.
If $[F]=[G]=0$, then we deal with classical cusp forms and hence, by Rankin-Selberg, $R_{F, F}(s)$ has at most a simple pole  and hence the Dirichlet series in \eqref{mellin} is $O(t^{-1})$ as $t \to 0+$.
For $X>e$ we have
\[
 \sum_{n\le X}\frac{|a_F(n)|^2}{n^k} 
 \le e\sum_{n\le X}\frac{|a_F(n)|^2}{n^{k+(\log X)^{-1}}}\le e\sum_{n \ge 1 }\frac{|a_F(n)|^2}{n^{k+(\log X)^{-1}}}=O(\log X).
\]
This proves \eqref{mixed} for $[G]=[F]=0$ too. Finally, an application of \eqref{mixed} to
$F+G$, $F-G$, $F+iG$ and $F-iG$ and polarisation implies 
\eqref{mixed} for all $F, G \in S_k^{(2)}(\Gamma)$.
\end{proof}

\begin{corollary}\label{progressions}
Let $M \in \mathbb N$ and $r \in \{0, \dots, M-1\}.$  Let $F\in M_k^{(2)}(\Gamma)$ such that $\mathcal S_{M,r}F \in S_k^{(2)}(K_\Gamma)$. Then
\begin{equation}\label{progression}
\lim_{X\to\infty}\frac{1}{(\log X)^2}
 \sum_{\substack{1 \le n\le X\\n\equiv r\, (M)}}
 \frac{|a_F(n)|^2}{n^k}
 =\frac{2(4\pi)^k}{\Gamma(k)}\|[\mathcal S_{M,r}F]\|_{K_\Gamma}^2.
\end{equation}
If $r\not\equiv s\pmod M$ and $\mathcal S_{M,s}F\in S_k^{(2)}(K_\Gamma)$ too, then
$\langle[\mathcal S_{M,r}F],[\mathcal S_{M,s}F]\rangle_{K_\Gamma}=0$. The condition $\mathcal S_{M,r}F \in S_k^{(2)}(K_\Gamma)$ is satisfied automatically when $F \in S_k^{(2)}(\Gamma).$
\end{corollary}
\begin{proof}
Theorem~\ref{main} applied to $\mathcal S_{M, r} F$ together with \eqref{proj} imply \eqref{progression}.
Because of \eqref{proj}, the left-hand side of  \eqref{mixed} applied to $\mathcal S_{M,r}F$ and $\mathcal S_{M,s}F$ with $r\not\equiv s\pmod M$ vanishes and thus Theorem~\ref{main} gives $\langle[\mathcal S_{M,r}F],[\mathcal S_{M,s}F]\rangle_{K_\Gamma}=0$.

Suppose now that $F \in S^{(2)}_k(\Gamma)$. Then, for $\gamma\in K$, $A_j\gamma A_j^{-1} \in \Gamma$ and thus $F|_kA_j$ are annihilated by $(\gamma_1-1)(\gamma_2-1)$ ($\gamma_i \in K$). Further, conjugation preserves parabolic elements and since, for every cusp $c$ of $K$, $A_j c$ is a cusp of $\Gamma$, rapid decay at cusps is preserved. Therefore
$F|_kA_j\in S_k^{(2)}(K)$ and so $\mathcal S_{M, r} F\in S_k^{(2)}(K)$. 
\end{proof}

For some elements of $S^{(2)}_k(\Gamma)$, the right-hand side of \eqref{progression} can be made explicit.
\begin{theorem}\label{product}
Let $g\in S_k(\Gamma)$. Suppose that $E: \HH \to \C$ is holomorphic, 
satisfies
\begin{equation}\label{Hchar}
 E(\gamma z)-E(z)
 =2 \pi i (C_+\ell_h(\gamma)+C_-\overline{\ell_h(\gamma)}),
 \qquad \gamma\in\Gamma,
\end{equation}
for some $C_+,C_-\in\C$ and an $h\in S_2(\Gamma)$. Suppose also that \(gE\) is holomorphic at infinity. Then, 
\begin{equation}\label{productdef}
 \mathcal S_{M,m}(gE)|_k(\gamma-1)
 =2 \pi i (C_+\sum_{r+s\equiv m\,(M)}\mathcal S_{M,r} g \, \ell_{\mathcal S_{M, s} h}(\gamma)
 +C_-\sum_{r-s\equiv m\,(M)}\mathcal S_{M,r} g \, \overline{\ell_{\mathcal S_{M, s} h}(\gamma)}),
\end{equation}
for all $\gamma \in  K$. Assume, in addition,
that $\mathcal S_{M,m}(gE)$ vanishes at every cusp of $K$. Then
$\mathcal S_{M,m}(gE)\in S_k^{(2)}(K)$ and, if the
nonzero $\mathcal S_{M,s}h$ in \eqref{productdef}
are pairwise orthogonal on $K$, we have
\begin{equation}\label{productnorm}
 \|[ \mathcal S_{M,m}(gE)]\|_{K}^2
 =\frac{4\pi^2}{V_K^2}\sum_{ s \pmod M}\|\mathcal S_{M, s}h\|_{K}^2
 \left(|C_+|^2\|\mathcal S_{M, m-s} g \|_{K}^2
      +|C_-|^2\|\mathcal S_{M,m+s} g \|_{K}^2\right).
\end{equation}
Consequently
\begin{align}\label{productenergy}
 &\lim_{X\to\infty}\frac{1}{(\log X)^2}
 \sum_{\substack{1 \le n\le X\\n\equiv m\,(M)}}
 \frac{|a_{gE}(n)|^2}{n^k}\\
 &\qquad=\frac{8\pi^2(4\pi)^k}{\Gamma(k)V_K^2}
\sum_{ s \pmod M}\|\mathcal S_{M, s}h\|_{K}^2
 \left(|C_+|^2\|\mathcal S_{M, m-s} g \|_{K}^2
      +|C_-|^2\|\mathcal S_{M,m+s} g \|_{K}^2\right).\notag
\end{align}
\end{theorem}
\begin{proof}
For each $j$ set $\widetilde g_j=g|_kA_j$ and
$\widetilde h_j=h|_2A_j$. Since $A_j\gamma A_j^{-1}\in\Gamma$,
 \eqref{Hchar} implies 
\begin{multline*}  \mathcal S_{M,m}(gE)|_k(\gamma-1)=\frac{1}{M} \sum_j \zeta_M^{-mj}(gE)|_k A_j(\gamma-1) \\
=\frac{2 \pi i}{M} \sum_j \zeta_M^{-mj}
 g|_k A_j\bigl(C_+\ell_{h|_2 A_j}(\gamma)
           +C_-\overline{\ell_{h|_2 A_j}(\gamma)}\bigr).
\end{multline*}
By the inversion of \eqref{proj}, we have $g|_k A_j=\sum_r\zeta_M^{rj} \mathcal S_{M, r}g$ and
$h|_2 A_j=\sum_s\zeta_M^{sj}\mathcal S_{M, s}h$. Substituting into the preceding display and changing the order of summation, we deduce, with the orthogonality of roots of unity, that only 
the terms $r+s\equiv m$ in the holomorphic part and
$r-s\equiv m$ in the antiholomorphic part remain. This proves
\eqref{productdef}. 
With this and \eqref{DD} we deduce \eqref{productnorm}. Finally
Corollary \ref{progressions} gives \eqref{productenergy}.
\end{proof}

We can now prove Corollary \ref{sqmean}.

{\it Proof of Corollary \ref{sqmean}}. Recall that, by Theorem \ref{exampleQ} and \eqref{quasi}, Theorem \ref{product} can be applied to $f$ with $C^+=0$, $C^-= -(4\pi \|f\|^2_{\Gamma_0(27)})^{-1}$ and $h=f=g$.  
A direct calculation implies $\|\mathcal{S}_{9, j} f\|_{K}^2=3 \|f\|^2_{\Gamma_0(27)}$ for $j=1, 4, 7$, $\|\mathcal{S}_{9, j} f\|_{K}^2=0$ for $j \neq 1, 4, 7$ 
and $V_K=108\pi.$ 
The matrix $A_1$ normalizes $K$, so $|_2A_1$ is unitary for the Petersson product on $K$. Since the nonzero $\mathcal S_{9,j}f$ are eigenvectors with distinct eigenvalues $\zeta_9^j$, they are pairwise orthogonal.
Applying this and \eqref{proj} to \eqref{productenergy} implies the result. 

We finally show that the second-order cusp form $\mathcal{S}_{9, m}B$ is non-trivial in the sense specified in the introduction.
\begin{corollary}\label{nontriv}
    For $m=3, 6$, $\mathcal{S}_{9, m} B$ is non-trivial.
\end{corollary}
\begin{proof}
    By \eqref{productdef}, the map \(\gamma \to \mathcal S_{9,m}(fE)|_2(\gamma-1)\) belongs to the space spanned by products of weight $2$ cusp forms with conjugates of modular symbols, viewed as maps from $K$ to $S_2(K)$. The positivity of the quotient norm computed in the proof of Corollary \ref{sqmean} also shows that the map is nonzero. On the other hand, if $g$ is a  linear combination of ordinary cusp forms and products of the form \eqref{trivial}, then the map $ \gamma \to g|_2(\gamma-1)$ belongs to the space spanned by products of weight $2$ cusp forms with actual modular symbols. Since these two spaces of maps have zero intersection, by the Eichler--Shimura
isomorphism, the forms $\mathcal S_{9,m}B$ are
non-trivial.
\end{proof}

\section{A rational basis of $S_k^{(2)}(N).$}\label{basis}
We will assume throughout this section that $g>0$ because, if $g=0$, by \cite[Theorem~2.1]{DO}, $S_k^{(2)}(N)=S_k(N)$ and so the assertion reduces to the classical rational-basis theorem.

We will first need an analogue of the Victor Miller basis for $S_{k, \mathbb Q}(N)$. To state the lemma, we recall the Weierstrass gaps at infinity, i.e. integers $n$ such that there does not exist a function holomorphic on $X \backslash \{ \infty \}$ with a pole of order $n$ at $\infty$. By \cite[Theorem III.5.3]{FK}, there are $g$ Weierstrass gaps at infinity:
\[
 1=n_1<\cdots<n_g\leq 2g-1.
\]

\begin{lemma}\label{Millerbasis} There is a $\mathbb Q$-basis $\mathcal S_k:=\{h_1,\ldots,h_d\}$ of $S_{k, \mathbb Q}(N)$ such that
\begin{equation}\label{VMbasis} a_{h_i}(p_j)=\delta_{ij} \qquad \text{and} \, \, 
a_{h_j}(n)=0\quad(n<p_j),
\end{equation}
for some integral $0<p_1<\cdots<p_d$. When $k=2$, we have that $d=g$ and $p_j=n_j$ ($j=1, \dots, g$) where $n_j$ are the Weierstrass gaps at infinity. To avoid confusion, when $k=2$ we denote the basis elements as $h_{2, j}$.
\end{lemma}
\begin{proof}
Consider a basis of $S_k(N)$ with integral Fourier coefficients at infinity.  By Gauss elimination on the matrix of sufficiently many initial Fourier coefficients of those basis elements, we can construct from it a basis $\mathcal S_k=\{h_1,\ldots,h_d\}$ of $S_k(N)$ with rational Fourier coefficients at infinity satisfying \eqref{VMbasis}.

Suppose now that $k=2$, so that $d=g$.
Suppose that $p_j$ is not a Weierstrass gap at infinity. Then there would exist a meromorphic function $g$
on $X$, regular away from infinity, with
$g(q)=cq^{-p_j}+O(q^{-p_j+1})$, where $c\ne0$.
Then the differential $g(q)\,h_{2, j}(q)\frac{dq}{q}$ will have a pole with residue $c$ at infinity and no other poles, contrary to the residue theorem for compact Riemann surfaces. Since there are exactly $g$ Weierstrass gaps, the increasing
sequence $p_1,\ldots,p_g$ coincides with $n_1,\ldots,n_g$. 
\end{proof}

To construct the basis of second-order forms, we will also need a general level analogue of the bases of spaces of weakly holomorphic modular forms defined in \cite{DJ}

\begin{lemma}\label{secondkind}
For every positive integer $n$ there is a rational weakly holomorphic modular form $e_n$ of weight $2$, holomorphic on $\mathbb H$ and cuspidal at every
cusp other than $\infty$, with
\[
 e_n=-nq^{-n}+O(q).
\]
\end{lemma}
\begin{proof} We will consider the quotients of the elements of $S_{2+m, \mathbb Q}(N)$ over a suitable modular unit of weight $m$. Let $\Delta_N$ be as in Theorems 6.5-6.7 of \cite{F}. By those theorems we have that \(\Delta_N\) has rational Fourier coefficients, is nonvanishing on \(\mathbb H\) and at cusps other than infinity, and satisfies
\[
\Delta_N=q^{v_N}(1+O(q)), \qquad \text{for some $v_N$.}
\]
Let $\rho_N$ be the weight of $\Delta_N$. 

Let \(L\) satisfy \(Lv_N>n\) and consider the $\mathbb Q$-vector space
\[
\mathcal V_L=\frac{1}{\Delta_N^L} S_{2+L\rho_N,\mathbb Q}(N). 
\]
By the choice of $\Delta_N$, every element of $\mathcal V_L$ is holomorphic on \(\mathbb H\), vanishes at the other cusps, and has pole order at most \(Lv_N-1\) at infinity. Further, by the residue theorem for differential forms on $X$, we see that the constant coefficient of each element of \(\mathcal V_L\) vanishes. Therefore, the  
principal-part map
\[
\mathcal V_L\longrightarrow
\operatorname{Span}_{\mathbb Q}
\{q^{-(Lv_N-1)},\ldots,q^{-1}\}
\]
has kernel \(S_{2,\mathbb Q}(N)\). We will show that it is onto: By \cite[Theorem 7.2]{F}, 
\begin{equation}\label{diffdim}
\dim M_{2+L\rho_N}(N)-\dim M_2(N)=Lv_N.
\end{equation}
Since $\dim M_{2+L\rho_N}(N)=dim S_{2+L\rho_N}(N)+s$ and $ \dim M_2(N)=\dim S_2(N)+s-1$, where $s$ is the number of cusps for $X$, we deduce from \eqref{diffdim} that
\[
\dim_{\mathbb Q}\mathcal V_L
=\dim S_{2+L\rho_N}(N)
=g+Lv_N-1.
\]
Since the kernel \(S_{2,\mathbb Q}(N)\) of the principal-part map has dimension \(g\) we see that the dimension of $\mathcal V_L/S_{2,\mathbb Q}(N)$ matches that of the span and hence the principal-part map is onto. Hence there is a weakly holomorphic form in $\mathcal V_L$ satisfying the properties of the lemma and having principal part \(-nq^{-n}\).
\end{proof}

Based on the forms constructed in the last two lemmas we now define some functions that will be needed for the construction of our rational bases of second-order forms. For each Weierstrass gap $n_j$ choose a $e_{n_j}$ as in Lemma \ref{secondkind} and let $h_{2, j}$ be as in Lemma \ref{Millerbasis} for weight $2$. Then, consider the (normalised) Eichler integrals of $h_{2, i}$ and of $e_{n_j}$, defined in \cite{LZ} and \cite{B+}
\begin{equation}\label{I}
 H_i:=I\left(h_{2,i}(q)\frac{dq}{q};q\right)
 =\sum_{m\geq1}\frac{a_{h_{2,i}}(m)}{m}q^m,
 \quad
 E_j:=I\left(e_{n_j}(q)\frac{dq}{q};q\right)
 =q^{-n_j}+\sum_{m\geq1}\frac{a_{e_{n_j}}(m)}{m}q^m.
\end{equation}
They satisfy $\frac{d}{dz} H_j=2 \pi i h_{2, j}$ and 
$\frac{d}{dz} E_j=2 \pi i e_{n_j}$. In particular, $E_j(z)=E_j(i)+2 \pi i \int_i^z e_{n_j}(w)dw$ which also shows that $E_j(z)$ is bounded at cusps other than $\infty.$

To construct the last class of forms we will need, we set $M=n_g-1\leq2g-2$. Let $\mathcal A_k(M)$ be the space of ordinary weight-$k$ forms holomorphic on $\mathbb H$, vanishing at all cusps other than $\infty$, and having a potential pole at $\infty$ of order $\le M$. 
Consider the map:
\[
 \pp_{\leq0}:\mathcal A_k(M)\longrightarrow
       \Span\{q^{-M},\ldots,q^{-1},1\}.
\]
Its kernel is $S_k$ and we have the following.
\begin{lemma}\label{cancel}
For $k\geq4$, this map is onto. For $k=2$, its image consists exactly of
the Laurent polynomials with zero constant coefficient. These assertions
hold over $\Q$ as well as over $\C$.
\end{lemma}
\begin{proof}
Let $D$  be the cusp divisor, and $s=\deg D$ the number of (inequivalent) cusps.
Classically, a cusp form $f$ of weight $2r$ can be identified with an $r$-differential $(2 \pi i)^rf(z)(dz)^r$, locally expressible at the cusp $c$ (up to a non-zero constant factor) as $f_c(q_c)\left ( \frac{d q_c}{q_c}\right )^r$, for the local uniformised $q_c$, and hence its poles at the cusps have order at most $r-1$. 
Near an elliptic point $A$ with effective stabiliser of order $e_A$, choose a local coordinate
$w$ in $\mathbb H$ centred at a representative of $A$,
on which a generator of the stabiliser acts by
$w\mapsto\zeta w$, where $\zeta$ is a primitive
$e_A$-th root of unity. Then $u=w^{e_A}$ defines
a local parameter on $X$ at $A$. A holomorphic invariant expression \(w^m(dw)^r\) must have \(m+r\) divisible by \(e_A\). Since
$
w^m(dw)^r
=e_A^{-r}u^{(m+r)/e_A-r}(du)^r,$
the corresponding $r$-differential on $X$ may have
a pole at $A$ of order at most
$\left\lfloor r\left(1-\frac1{e_A}\right)\right\rfloor$. Conversely, this pole bound ensures that we have holomorphicity at the elliptic fixed point.
In view of this we set 
$$
T_r=\sum_{A \, \, \text{elliptic}}
\left\lfloor r\left(1-\frac1{e_A}\right)\right\rfloor A.
$$
We deduce that, if $\eta$ is a  nonzero rational differential on $X$ with divisor $K_X$, the assignment $g \to g \eta^r$ identifies $L(rK_X+(r-1)D+T_r)$ to $S_{k}(N)$, viewed as a space of $r$-differentials. Hence, with Riemann-Roch
\begin{multline}\label{RR}\dim(S_{k}(N))=\dim (L(rK_X+(r-1)D+T_r)) 
\\=\deg(rK_X+(r-1)D+T_r)+1-g+\dim (L(K_X-rK_X-(r-1)D-T_r)).
\end{multline}
Since $\deg(K_X)=2g-2$ and $\deg(D)=s$, we have
$$\deg(K_X-rK_X-(r-1)D-T_r)=(1-r)(2g-2+s)-\deg(T_r).$$  If $r>1$ and $g>0$, this is negative and hence \eqref{RR} becomes
$\dim(S_{k}(N))=(2r-1)(g-1)+(r-1)s+\deg(T_r).$
To pass to $\mathcal A_k(M)$, we allow $q^{-M}$ at infinity instead of $q^1$. Hence replacing $rK_X+(r-1)D+T_r$ by $rK_X+(r-1)D+T_r+(M+1)\infty$ in the above computation we obtain
$\dim(\mathcal A_{k}(M))=(2r-1)(g-1)+(r-1)s+\deg(T_r)+M+1.$ Therefore, when $k \ge 4$
$$\dim\mathcal A_k(M)-\dim S_k=M+1=\dim( \Span\{q^{-M},\ldots,q^{-1},1\})$$
and since the kernel is $S_k$, $\pp_{\leq 0}$ is onto. 

For $k=2$, we have $T_1=0$. The differential associated to a weight $2$ form $f$ has the local expression $f(q)\frac{dq}{q}$ at infinity and only one possible pole. Therefore its residue is the constant Fourier coefficient at infinity and, by the residue theorem for Riemann surfaces, it must be zero. This implies that the range of $\pp_{\leq0}$ is contained in $\Span\{q^{-M},\ldots,q^{-1}\}$. On the other hand, by Riemann-Roch, $\dim(\mathcal A_{2}(M))=\dim L(K_X+(M+1)\infty)=g+M$ and, since the kernel is $S_2$ with dimension $g$, the image of $\pp_{\leq0}$ is exactly $\Span\{q^{-M},\ldots,q^{-1}\}$.

Finally, we note that, all divisors and the principal-part maps at infinity are defined over
$\Q$. In particular, $T_r$ is defined over $\Q$, since
the sets of elliptic points of each effective
stabiliser order are Galois invariant. Thus, the same dimension computations and linear equations over $\Q$ prove the assertions over $\Q$ too.
\end{proof}
This lemma allows us to choose rational forms $C_{k,\ell}$ in $\mathcal A_k(M)$ such that 
 $C_{k,\ell}=q^\ell+O(q),$ for $ -M\leq\ell\leq0$ if $k\geq4$ and $ -M\leq\ell\leq-1$, if $k=2$
and vanishing at all other cusps. 

\subsection{The case $k \ge 4$.}
Let $\{h_1,\ldots,h_d\}$ be the rational basis of $S_k(N)$ given in Lemma \ref{Millerbasis}. If 
$a_{h_\ell}(n)$ is the $n$-th Fourier coefficient at infinity of $h_\ell$, define
\begin{equation}\label{G}
 G_{\ell ,j}=h_\ell E_j-\sum_{n=1}^{n_j}a_{h_\ell}(n)C_{k,n-n_j}.
\end{equation}
\begin{theorem}\label{highbasis}
For even $k\geq4$, a basis of $S^{(2)}_k$ is
\begin{equation}\label{highlist}
 \{h_\ell, h_\ell H_i, G_{\ell,j}; \, \,  1\leq  \ell \leq d,\ 1\leq i,j\leq g \}.
\end{equation}
All coefficients at $\infty$ are rational, and this is also a $\Q$-basis of
$S^{(2)}_{k,\Q}$. 
\end{theorem}
\begin{proof}
All elements $g_m$ of the set in \eqref{highlist} are holomorphic on $\mathbb H$. By construction, they have rational Fourier coefficients at infinity and they vanish at all cusps other than infinity. Clearly $h_\ell$ and $h_\ell H_i$ vanish at infinity. To verify that $G_{\ell, j}$ vanishes there too, we note that only the leading term $q^{-n_j}$ of $E_j$ contributes non-positive powers
to $h_\ell E_j$. Therefore the only possible terms of $h_\ell E_j$ with non-positive exponents of $q$ are
$a_{h_{\ell}}(1)q^{1-n_j}, \dots, a_{h_{\ell}}(n_j)q^{0}$. These are cancelled  by the finite sum in \eqref{G}, which, at the same time does not introduce additional non-positive powers, thanks to the construction of $C_{k, n-n_j}$. Thus all $g_m$ are cuspidal.

It is easy to see that, for all $\gamma \in \Gamma_0(N)$ and $z \in \mathbb H,$ 
\begin{equation}\label{2ndord} ((h_{\ell} H_i)|_k(\gamma-1))(z)=2 \pi i h_\ell(z) \int^{\gamma z}_z h_{2, i}(w)dw, \quad (G_{\ell, j}|_k(\gamma-1))(z)=2 \pi i h_\ell(z) \int^{\gamma z}_z e_{n_j}(w)dw.\end{equation}
 Since $h_{2, i}, e_{n_j}$ have weight $2$, the integrals are constant. Thus $(h_{\ell} H_i)|_k(\gamma-1), G_{\ell, j}|_k(\gamma-1) \in S_k(N).$ 

Furthermore, the differentials associated with
$h_{2,i}$ and $e_{n_j}$ have zero residues at all
cusps. Consequently, the period integrals in
\eqref{2ndord} vanish for parabolic $\gamma$.
Therefore all $g_m$ in \eqref{highlist} are elements
of $S_k^{(2)}(N)$ and, indeed, of
$S_{k,\Q}^{(2)}(N)$.

To show the linear independence, suppose that, for some $\mu_\ell, c_{\ell, i}, d_{\ell, j} \in \C$,
\begin{equation}\label{linindep0}\sum_{\ell} \mu_\ell h_{\ell}+\sum_{\ell, i} c_{\ell, i} h_{\ell} H_i+\sum_{\ell, j} d_{\ell, j} G_{\ell, j}=0. \end{equation} Upon acting with $|_k(\gamma-1)$, \eqref{2ndord} gives
\begin{equation}\label{linindep}\sum_{\ell} h_{\ell} \left ( \sum_i c_{\ell, i} 2 \pi i \int_z^{\gamma z}h_{2, i}(w)dw+\sum_{j} d_{\ell, j}2 \pi i \int_z^{\gamma z}e_{n_j}(w)dw \right )=0.\end{equation}
 Since the integrals are constants, the linear
independence of $\{h_\ell\}$ implies that, for each
$\ell$, the function
$\sum_i c_{\ell,i}H_i+\sum_j d_{\ell,j}E_j$
is $\Gamma_0(N)$-invariant and thus induces a
meromorphic function on $X$, holomorphic away
from infinity. By the construction of $E_j$,
its principal part at infinity is
$\sum_j d_{\ell,j}q^{-n_j}$.
Hence, if any $d_{\ell,j}$ were nonzero, this function
would have a pole of order equal to the largest $n_j$
for which $d_{\ell,j}\ne0$, contradicting the
definition of a Weierstrass gap.

Thus $d_{\ell,j}=0$ for all $\ell,j$.
The remaining function $\sum_i c_{\ell,i}H_i$
is holomorphic on the compact Riemann surface $X$
and is therefore constant.
Differentiating and using the linear independence
of the $h_{2,i}$, we deduce that $c_{\ell,i}=0$
for all $\ell,i$. Finally, \eqref{linindep0} implies
$\mu_\ell=0$ for all $\ell$.

Since by \cite[Theorem 2.1]{DO}, $\dim(S_k^{(2)}(N))=(2g+1)d$, the $(2g+1)d$ linearly independent functions $g_m$ form a basis of $S_k^{(2)}(N)$ over $\mathbb C.$

To show that $\{g_m\}$ forms a $\Q$-basis of
$S^{(2)}_{k,\Q}(N)$ too, we note that, by the linear
independence of the $g_m$, there exist $(2g+1)d$
Fourier indices for which the coefficient matrix
of the $\{g_m\}$ is invertible. This matrix is rational.
If $f\in S^{(2)}_{k,\Q}(N)$ and $f=\sum_m c_m g_m$,
upon comparing the coefficients corresponding to
those $(2g+1)d$ indices, we obtain a linear system
over $\Q$ whose unique solution $(c_m)_m$ must
therefore be rational. This proves the final
assertion as well as
$
S^{(2)}_{k,\Q}(N)\otimes_\Q\C=S^{(2)}_k(N).$
\end{proof}

\subsection{The case of weight $2$}
Let $\{h_{2, 1},\ldots,h_{2, d}\}$ be the rational basis of $S_2(N)$ given in Lemma \ref{Millerbasis}. Set
\begin{equation}\label{U}
 U_{\ell, j}=h_{2, \ell} E_j-\sum_{n=1}^{n_j-1}a_{h_{2, \ell}}(n)C_{2,n-n_j}.
\end{equation}

\begin{theorem}\label{weighttwo}
For $g>0$, a rational Fourier-coefficient basis of $S^{(2)}_2(N)$ is
\begin{equation}\label{twolist}
\{h_{2,i},\quad h_{2,i}H_j,\quad
U_{i,m}\ (m\neq i),\quad
U_{\ell,\ell}-U_{g,g}\ (\ell\neq g);
\quad 1\leq i,j,m,\ell\leq g\}.
\end{equation}
It is also a $\Q$-basis of $S^{(2)}_{2,\Q}(N)$. 
\end{theorem}
\begin{proof}
The holomorphicity on $\mathbb H$, the rationality of the Fourier coefficients at infinity and the vanishing at all cusps other than infinity for all elements of the set in \eqref{twolist} is verified as in the proof of Theorem \ref{highbasis}. To verify that $U_{i, m}$ ($i \neq m$) and $U_{i, i}-U_{g, g}$ vanish at $\infty$, we note, as in the proof of the last theorem, that  $U_{i, j}=\delta_{ij}+O(q)$. 

The invariance under parabolics, the modularity upon acting with $|_2(\gamma-1)$ and the linear independence are shown as in the case of weight $k \ge 4.$

Since by \cite[Theorem 2.1]{DO}, $\dim(S_2^{(2)}(N))=(2g+1)g-1$, the $(2g+1)g-1$ linearly independent functions $g_m$ form a basis of $S_2^{(2)}(N)$ over $\mathbb C.$

The fact that \eqref{twolist} forms a $\mathbb Q$-basis of $S^{(2)}_{2, \mathbb Q}(N)$ follows exactly as in the case of $k \ge 4.$
\end{proof}
For some applications, it is convenient to decompose elements of $S^{(2)}_{k, \mathbb Q}(N)$ in terms of functions that originate in our basis elements of Theorems \ref{highbasis} and \ref{weighttwo} but may have exponential growth at the cusps.
\begin{corollary}    \label{altdec} 
 Let $k \ge 2.$ For each $f \in S^{(2)}_{k, \mathbb Q}(N)$, there is a weight $k$ weakly holomorphic modular form $f_0$ for $\Gamma_0(N)$ with rational Fourier coefficients at infinity and $s_j, t_j \in S_{k, \mathbb Q}(N)$ such that
\begin{equation}
    \label{weakdecom}
f=f_0+\sum_{j=1}^g s_j H_j+\sum_{j=1}^g t_j E_j.\end{equation}
\end{corollary}
\begin{proof}
    Suppose $k \ge 4.$ By Theorem \ref{highbasis}, $f$ can be written as a linear combination of  $h_\ell, h_\ell H_i, G_{\ell,j}$ for $1\leq  \ell \leq d,\ 1\leq i,j\leq g.$ By \eqref{G}, $G_{\ell, j}$ is a linear combination of $h_\ell E_j$ and $C_{k, n-n_j}$ ($n=1, \dots n_j$). Since $C_{k, n-n_j}$ are weakly holomorphic, we can therefore rearrange to obtain the desired decomposition of $f.$ The conclusion for $k=2$ follows analogously by using \eqref{U}.
\end{proof}

\section[Denominators of Fourier coefficients of second-order forms]{Denominators of Fourier coefficients of second-order cusp forms}\label{Den}
As mentioned in the introduction, the Fourier coefficients of cusp forms with rational Fourier expansion at infinity have, classically, bounded denominators. This is no longer the case for second-order forms, but we can still determine their divisibility properties and growth. 

We introduce the following notation. For $x\in\Q$, let $\den(x)$ be its positive denominator in lowest terms with $\den(0)=1$. For $F=\sum_{n\ge1}c_F(n)q^n$, set
\[
 D_F(X)=\operatorname{lcm}_{1\le n\le X }\den(c_F(n)).
\]

\begin{lemma}\label{lem:upper}
For $F=\sum_{n\ge1}c_F(n)q^n\in S^{(2)}_{k,\Q}(N)$ there is an integer $C_F>0$
such that
\[
 C_F\,\operatorname{lcm}(1,\ldots,n-1)c_F(n)\in\Z \quad \text{for $n\ge1$.}
\] Consequently, 
$ D_F(X)\mid C_F\operatorname{lcm}(1,\ldots,\lfloor X\rfloor-1)$ and \begin{equation}\label{limit}
\limsup_{X\to\infty}\frac{\log D_F(X)}X\le1.
\end{equation}
\end{lemma}
\begin{proof} A weakly holomorphic congruence modular form $g(z)$ with rational
Fourier coefficients has bounded denominators. Indeed, for $n$ large enough to ensure that $\Delta(z)^n g(z)$ is a holomorphic cusp form, we write $g(z)=\Delta(z)^{-n} \left ( \Delta(z)^n g(z) \right ).$ The claim follows because $\Delta(z)^n g(z)$ has bounded denominators and $\Delta(z)^{-n}$ has integral Fourier coefficients. 

Assume now that $k>2$ and let $F$ be expressed in terms of the basis \eqref{highlist}. From the property we just proved, the denominators of all Fourier coefficients of the finitely many forms $C_{k, j}$, $h_\ell$, $h_{2, i}$ and $e_{n_j}$ all divide
some fixed positive integer $D$. The latter two families, with \eqref{I}, imply that the denominators of $a_{H_i}(m)$ and
$a_{E_j}(m)$ divide $Dm$ for $m\ge1$. Since the basis \eqref{highlist} involves products of \(E_j\) and \(H_i\) with the cuspidal \(h_\ell\), we deduce that 
the denominators of $a_{h_\ell E_j}(n)$ and $a_{h_\ell H_i}(n)$ divide $D^2 \operatorname{lcm}(1,\ldots, n-1)$. Each basis element in \eqref{highlist} therefore has its $n$-th
coefficient denominator dividing
$D^2\operatorname{lcm}(1,\ldots,n-1)$.
Taking $C_F=D^2C$, where $C$ clears the denominators
of the rational coefficients expressing $F$ in this
basis, proves the assertion. The case $k=2$ is entirely analogous.
Equation \eqref{limit} follows
from the prime number theorem in the form
$\log\operatorname{lcm}(1,\ldots,Y)\sim Y$.
\end{proof}

We will show a Mittag-Leffler-type result for $X_0(N)$ reduced modulo a prime $p.$
For a basis $\{h_{2,1}, \dots, h_{2, g}\}$ of $S_{2, \mathbb Q}(N)$ as in Lemma \ref{Millerbasis} and
$e_{n_j}$ as in Lemma \ref{secondkind}, for the Weierstrass gaps $n_1, \dots n_g$, we set 
$$ \omega_i=h_{2, i}(q)\frac{dq}{q} \qquad  \eta_j=e_{n_j}(q)\frac{dq}{q}, \quad (i, j=1, \dots, g).$$
We recall that \(X_0(N)\) has good reduction at all primes not dividing \(N\).
In particular, outside a set $S_0$ of finitely many primes, its reduction \(X_p/\mathbb F_p\) is a smooth projective curve of genus \(g\) such that the point $P_{\infty}$ of \(X_0(N)\) corresponding to the cusp infinity
reduces to a rational $P_{\infty, p}$. 
For $p \not \in S_0$, $q$ remains a local parameter after reduction modulo $p$. 
We let $\overline{\omega_i}, \overline{\eta_j}$ be the reductions modulo $p$, where $p$ is a prime $>2g$ outside $S_0$ and not dividing any of the finitely many denominators of the Fourier coefficients of $\omega_i, \eta_j$. We denote the exempted set of primes by $S.$ 
After enlarging \(S\) by finitely many further primes, 
the reductions of the $\omega_i$ are holomorphic,
and those of the $\eta_j$ are holomorphic away from
$P_{\infty,p}$, with the prescribed principal parts
at $P_{\infty,p}$.
Hence $\overline{\omega_i}$ is holomorphic in $X_p$ and $\overline{\eta_j}$ is holomorphic away from $P_{\infty, p}$ 
with principal part $-n_j q^{-n_j}\frac{dq}{q}$ at infinity. Note that the latter is non-trivial because $p>2g>n_j.$ Finally, since \(a_{h_{2, i}}(n_j)=\delta_{ij}\),  \(\overline{\omega_i}\) are linearly independent and hence form a basis of the \(g\)-dimensional space of holomorphic differentials on \(X_p\). 

With these observations we can show the following. 

\begin{lemma}\label{lem:principalparts}
Let $Y$ be a connected smooth projective curve
of genus $g\ge 1$ over a field $k$, let $Q\in Y(k)$,
and let $q$ be a local parameter at $Q$.
Let $\omega_1,\ldots,\omega_g$ be a basis of
$H^0(Y,\Omega_Y^1)$. Then, for $M\ge 2g-1$,
$\psi(q):=\sum_{m=1}^M t_mq^{-m}$, ($t_m\in k$) is the principal part at $Q$ of a rational function on $Y$ with no other pole if and only if
\begin{equation}\label{eq:rescriterion}
 \Res_Q(\psi\omega_i)=0
 \qquad(1\le i\le g).
\end{equation}
\end{lemma}

\begin{proof}
If $R$ is a function over $k$ with principal part
$\psi(q)$ at $Q$, the residue theorem over $k$,
applied to each $R\omega_i$, implies
\eqref{eq:rescriterion}. Conversely,
Riemann--Roch gives
\[
 \dim_k L(MQ)=M+1-g,
\]
because $\deg(K_Y-MQ)<0$. Since the kernel of the
principal-part map $\operatorname{pp}_{\le-1}$
of $L(MQ)$ is $k$, the space of principal parts
of functions in $L(MQ)$ has dimension $M-g$.

On the other hand, the map
$ \alpha:\bigoplus_{m=1}^M kq^{-m}\longrightarrow k^g$
given by
\[
 \alpha\left(\sum_{m=1}^M t_mq^{-m}\right)
 =
 \bigl(\Res_Q(q^{-m}\omega_i)\bigr)_{
             \substack{1\le i\le g\\1\le m\le M}}
 (t_1,\ldots,t_M)^T
\]
has a kernel of dimension $M-g$. This is because its
matrix has rank $g$ since otherwise, a nonzero linear
combination of $\omega_i$ would vanish at
$Q$ to order at least $M\ge 2g-1$ (impossible for a nonzero holomorphic differential).

Since, by the necessity part of the proof,
the image of $\operatorname{pp}_{\le-1}$
is contained in $\ker(\alpha)$, equality
of dimensions implies sufficiency.
\end{proof}

\begin{lemma}\label{lem:nonvanishing}
For every prime $p \not \in S$,
\begin{equation}\label{eq:nonvanishing}
 \bigl(\overline{a_{h_{2, 1}}(p)},\ldots,\overline{a_{h_{2, g}}(p)},
       \overline{a_{e_{n_1}}(p)},\ldots,\overline{a_{e_{n_g}}(p)}\bigr)\ne0
       \quad\text{in }\F_p^{\,2g}.
\end{equation}
\end{lemma}
\begin{proof} Suppose, for contradiction, that every entry in \eqref{eq:nonvanishing} is zero.
Since $\overline{a_{h_{2, i}}(p)}=0$, we have
$\Res_{P_{\infty, p}}(q^{-p}\overline{\omega_i})=0$ for $1\le i\le g.$
By Lemma \ref{lem:principalparts} applied to $
(k,Y,Q,q)=(\mathbb F_p,X_p,P_{\infty,p},q)$, there is a rational function
$R$ on $X_p$, holomorphic away from $P_{\infty, p}$, such that, for some $c_j \in \mathbb F_p$,
\begin{equation}\label{eq:Rexpansion}
 R=q^{-p}+c_0+\sum_{n\ge1}c_nq^n.
\end{equation}
Since we work in $\mathbb F_p$, the derivative of $q^{-p}$ is zero. Hence
$dR$ is holomorphic at $P_{\infty, p}$, and is also holomorphic everywhere
else. Its expansion is
\[
 dR=\left(\sum_{n\ge1}n c_nq^n\right)\frac{dq}{q}.
\]
Since $R\eta_j$ has no pole away from $P_{\infty, p}$, its residue at $P_{\infty, p}$
is zero. With Lemma \ref{secondkind}, we obtain
\begin{equation}\label{eq:residueidentity}
 0=\Res_{P_{\infty, p}}(R \overline{\eta_j})=\overline{a_{e_{n_j}}(p)}-n_j c_{n_j}=-n_j c_{n_j}.
\end{equation}
Since $\overline{\omega_i}$ form a basis of the space of holomorphic differentials of $X_p$ and $dR$ belongs to that space, we have $dR=\sum_{i=1}^g \lambda_i \omega_i$ for some $\lambda_i \in \mathbb F_p$. By comparing the coefficients of $q^{n_j-1} dq$ we get
$n_j c_{n_j}=\sum_{i=1}^g \lambda_i \overline{a_{h_{2, i}}(n_j)}=\lambda_j$, because $a_{h_{2, i}}(n_j)=\delta_{ij}$. By \eqref{eq:residueidentity}, we deduce that $\lambda_j=0$ and hence $dR=0$.

From \cite[Prop. II.2.11(a),(c)]{Sil} we deduce that $[\mathbb F_p(X_p):\mathbb F_p(X_p)^p]=p$. Hence, if $s \in \mathbb F_p(X_p)$, is a local parameter at $P_{\infty, p}$, $[\mathbb F_p(X_p)^p(s): \mathbb F_p(X_p)^p]=1$ or $p$. It cannot equal $1$ because the zero of $s$ is simple and hence $s \not \in \mathbb F_p(X_p)^p$. Thus, $[\mathbb F_p(X_p)^p(s): \mathbb F_p(X_p)^p]=p$ and $\{1, \dots, s^{p-1}\}$ is a basis of $\mathbb F_p(X_p)$ over $\mathbb F_p(X_p)^p$. Therefore, for some $d_j \in \mathbb F_p(X_p)$, $R=\sum d_j^p s^j$. We obtain
$$0=dR=\left ( \sum_{j=1}^{p-1}j \, d_j^p s^{j-1} \right ) ds, \quad \text{and hence (since $ds \neq 0$), $d_1=\dots=d_{p-1}=0$}$$ which implies $R=d_0^p.$ By \eqref{eq:Rexpansion},
$d_0$ has only a simple pole at $P_{\infty, p}$, i.e. $d_0=d \, q^{-1}+O(1)$ ($d \in \mathbb F_p$). Since $\overline{\omega_1}=(1+O(q))dq$, $d_0 \, \overline{\omega_1}=(d q^{-1}+O(1))dq$ and hence $\Res_{P_{\infty, p}}(d_0 \, \overline{\omega_1})=d \neq 0.$ This is a contradiction because $d_0 \, \overline{\omega_1}$ is a differential on $X_p$ with no other poles. 
\end{proof}

\subsection{A Clausen-von Staudt-like theorem}\label{sec:vS}
\begin{theorem}\label{thm:full}
Suppose $F\in S^{(2)}_{k,\Q}(N)$ with a decomposition \eqref{weakdecom} such that $\{s_1, \dots, s_g, t_1, \dots, t_g\}$ is linearly independent. Consider $2g$ Fourier coefficients of $s_j, t_j$ forming an invertible matrix and let $B_F$ be the largest of the indices. Then there is a finite set of primes $S_F$ such that, for every $p\notin S_F$, the
first index $n_p$ for which $p\mid\den(a_F(n_p))$ satisfies
\begin{equation}\label{eq:first}
 p+1\le n_p\le p+B_F\qquad \text{and} \quad p\Vert\den(a_F(n_p)).
\end{equation}
In particular every sufficiently large prime occurs in a denominator,
and
\begin{equation}\label{eq:maxgrowth}
 \log D_F(X)\sim X.
\end{equation}
\end{theorem}
\begin{proof}
We define a finite set $S_F$ of excluded primes as follows: We exclude the primes dividing the numerator or denominator of the determinant of that invertible matrix. We further exclude $S$, $\{p \, \text{prime}; p \le B_F\}$ and the primes dividing the denominators of the Fourier coefficients of $f_0, s_j, t_j$ in \eqref{weakdecom}. 
By construction of $S_F$, the reductions $\overline{s_j}, \overline{t_j}$ ($j=1, \dots g$) modulo $p \notin S_F$ are linearly independent. 

Lemma \ref{lem:nonvanishing} implies that the function
\[
 G_p(q)=\sum_{j=1}^{g}
          \overline{a_{h_{2, j}}(p)} \, \overline{s_j(q)}+
          \sum_{j=1}^{g}
          \overline{a_{e_{n_j}}(p)} \,\overline{t_j(q)}
\]
is nonzero, with
 $1\le \ord_qG_p\le B_F.$

The $n$-th Fourier coefficient of $s_j H_j$ (resp. $t_j E_j$) in the expression \eqref{weakdecom} of $F$ has the form \begin{equation}
\label{staudtform}\sum_{m \neq 0} a_{s_j}(n-m)\frac{a_{h_{2, j}}(m)}{m}, \qquad (\text{resp.} \, \, \sum_{m \neq 0} a_{t_j}(n-m)\frac{a_{e_{n_j}}(m)}{m}) .\end{equation} Since the only negative indices $m$ occurring
in \eqref{staudtform} are $m=-n_j$, and since
$p>2g>n_j$, these indices cannot introduce
$p$-denominators.
Hence, if $p \notin S_F$, the only possibility of divisibility of $\den(a_F(n))$ by $p$ is due to the $m \le n-1$ in the denominator in \eqref{staudtform}. Therefore, for $n \le p$ $p \nmid \den(a_F(n))$ and, for $
n \le 2p$, $p^2 \nmid \den(a_F(n))$.

This implies that, for $n=p+1, \dots, 2p$, the reduction in $\mathbb F_p$ of $p \left ( \sum a_{s_j}(n-m) a_{h_{2, j}}(m)/m\right)$ (resp. $p \left ( \sum a_{t_j}(n-m) a_{e_{n_j}}(m)/m\right)$) equals 
$\overline{a_{h_{2, j}}(p)} \, \overline{a_{s_j}(n-p)}$ (resp. $\overline{a_{e_{n_j}}(p)} \, \overline{a_{t_j}(n-p)}$). Since, in addition, the reduction in $\mathbb F_p$ of $p a_{f_0}(n)$ is $0$, combining all pieces of $F$ according to \eqref{weakdecom}, we conclude that, for $1 \le j \le B_F<p$ (recall that $S_F$ contains the primes $p \le B_F$),
\[
 \overline{p\,a_F(p+j)}=\overline{a_{G_p}(j)}.
\]
For $j<\ord_q G_p$, the right-hand side is zero, so
$p\nmid\den(a_F(p+j))$. For $j=\ord_qG_p$ it is nonzero, so
$p\mid\den(a_F(p+\ord_q G_p))$. Further, as mentioned above $p^2 \nmid \den(a_F(n))$ in this range. The first index $n_p$ with the properties stated in the theorem is therefore exactly $n_p=p+\ord_qG_p \in [p+1, p+B_F]$, and we have $p\Vert\den(a_F(n_p))$.

Every prime $p\notin S_F$ with $p\le X-B_F$ divides $D_F(X)$. Hence
\[
 \log D_F(X)\ge\sum_{\substack{p\le X-B_F\\p\notin S_F}}\log p
 =X+o(X).
\]
Combining with Lemma \ref{lem:upper}, we deduce the limit. 
\end{proof}

\subsubsection{Application}
The last theorem implies a result about the divisibility properties of the normalised values of the shifted convolutions $\widehat D_{f, f}(h; s)$. It is natural to expect that, to this end, the function to apply the theorem to is 
$\mathcal S_{9, m}(f E)$, since by \eqref{coeffform}, it has the normalised shifted convolutions as its Fourier coefficients. However, we cannot do so directly because its
decomposition in the form \eqref{weakdecom} does not satisfy the linear independence condition of Theorem \ref{thm:full}. We therefore consider a suitable variation of $f(z) E(z)$ which does satisfy that condition.
\begin{proposition}
    \label{Dhat} For every prime $p \equiv 2 \mod 3$ large enough, the smallest $n$ for which $p$ divides the denominator of $$S_n:=\frac{\widehat D_{f, f}(n; 1)}{4 \pi \|f \|^2_{\Gamma_0(27)}}$$ is $n_p=p+1$. We then have $p || \den \left ( S_{p+1} \right ).$
\end{proposition}
\begin{proof} We modify $B(z)=f(z) E(z)$, for $f(z)= \eta(3z)^2 \eta(9z)^2$ so that Theorem \ref{thm:full} is applicable to it. With the notation of \eqref{H} and \eqref{B} we set
$$F(z):=\eta(3z)^8 u_f(z)+f(z)^2 E(z).$$ With \eqref{quasi}, we deduce that $F$ satisfies the second-order transformation law in weight $4$. It further vanishes at the cusps because, on the one hand, $E$ is holomorphic on \(\mathbb H\), has a simple pole at infinity, and is bounded at the other cusps and, on the other, $u_f$ is bounded at every cusp. Therefore, $F \in S^{(2)}_{4, \mathbb Q}(27)$, because, clearly, it has rational Fourier coefficients at $\infty$. 

Since the genus $g$ of $\Gamma_0(27)$ is $1$, we have the only Weierstrass gap is $n_1=1$. For $N=27$, choose
$e_1=(2\pi i)^{-1}E'(z)$ in Lemma \ref{secondkind}.
Then $H_1=u_f$ and $E_1=E$. Then $F$ is already decomposed as in Corollary \ref{altdec} with $f_0=0$, $H_1=u_f$, $E_1=E$, $s_1(z)=\eta(3z)^8$ and $t_1(z)=f(z)^2.$ Since $\eta(3z)^8=q+O(q^4)$ and
$f(z)^2=q^2+O(q^5)$, the coefficient matrix of
$s_1,t_1$ at Fourier indices $1,2$ is invertible.
We may therefore apply Theorem \ref{thm:full} with $B_F=2$. Therefore, for primes $p$ outside a finite set $S_F$, the first index $n_p$, for which $p|\den(a_F(n_p))$ is either $p+1$ or $p+2$ and $p|| \den(a_F(n_p)).$

To relate this to $S_n$ we use \eqref{AM} to obtain
\begin{equation}
    \label{AMcomb} F(z)=f(z) \left ( \sum_{n \ge 1} S_n q^n\right )+\frac{f(z)}{8} \left ( 9E_2(27 z)-E_2(9z)\right )+\eta(3z)^8 u_f(z).
\end{equation}
The second summand in the RHS has integer Fourier coefficients. 

The third term does have non-integral Fourier coefficients, but, for the specific $f(z)$ we work with we have $a_f(n)=0$ unless $n \equiv 1 \mod 3$. Therefore, if $p \equiv 2 \mod 3$, the coefficients of $u_f(z)=\sum a_f(n)/n \, q^n$, for $1 \le n \le 2p-1$ have denominators coprime to $p$. Since $\eta(3z)^8 \in q \mathbb Z[[q]]$, this implies 
that the denominators of the first $2p$ coefficients of $\eta(3z)^8 u_f(z)$ are coprime to $p$. 

Finally, since $f(z)=q+q^2 \mathbb Z[[q]]$, the $(m+1)$-th Fourier coefficient of the first summand of \eqref{AMcomb} is an integral linear combination of $S_1, \dots, S_{m}$. 

These three facts together imply that, for $p \equiv 2 \mod 3$, the first $n$ for which $p | \den(a_F(n))$ is also the first $n$ for which $p | \den(S_{n-1})$. 
From the application of Theorem \ref{thm:full} to $F$ above, we deduce that the first index $n_p$ for which $p | \den(S_{n})$ is either $p$ or $p+1$ and that $p || \den(S_{n_p})$. 

To show that $n_p=p+1$, we note that \eqref{AM} and the $q$-expansions of the functions in its RHS imply that $S_n=0$ unless $3|n$. Therefore, since $p \equiv 2 \mod 3$, $n_p$ cannot be $p$.
\end{proof}

\subsection{A uniform local sharpness result}\label{sharp}
For the next results we will need a meromorphic analogue of Definition \ref{2ndordform}. Throughout this subsection,
we allow $\Gamma$ to be a discrete subgroup of
$\mathrm{SL}_2(\mathbb R)$ commensurable with
$\mathrm{SL}_2(\mathbb Z)$. We let meromorphic modular forms of weight $k$ for $\Gamma$ be meromorphic $f: \mathbb H \to \mathbb C$ that are $\Gamma$-invariant under the action $|_k$ and meromorphic at the cusps, i.e. its expansion at each cusp has a finite Laurent principal part. We denote their space by $R_k(\Gamma).$ 

Then we can state the following.
\begin{definition}
A meromorphic second-order modular form of weight $k \in 2 \mathbb N$ for $\Gamma$ is a meromorphic function $f$ on $\mathbb H$ satisfying
$f|_{k}(\pi-1)=0$ for parabolic $\pi\in\Gamma$,
 \begin{equation}
     \label{transfR}
 f|_{k}(\gamma-1) \in R_k(\Gamma),
 \quad \gamma \in\Gamma 
 \end{equation}
such that $f$ is meromorphic at the cusps. 

We denote the space of such forms by $R_{k}^{(2)}(\Gamma)$, or, if $\Gamma=\Gamma_0(N)$, by $R_{k}^{(2)}(N)$.  
\end{definition}

Let $X=X_{\Gamma}/\mathbb Q$ be a connected smooth
projective curve of genus $g$. Let
$\omega_1,\ldots,\omega_{2g}$ be rational
differentials of the second kind whose cohomology
classes form a basis of $H^1_{\mathrm{dR}}(X/\mathbb Q)$.
Fix a rational point $b$ and a local parameter $q$
 at $b$ defined over $\Q$, and a local branch of the inverse of the uniformisation map near $b$.
We denote by $I_i$ the meromorphic function on
$\mathbb H$ such that $dI_i$ is the pullback of
$\omega_i$, normalised so that its local expansion
is $I(\omega_i;q)$.

We call an ordinary meromorphic modular form $h$
of weight $2$ rational if its associated differential
$2\pi i h(z)\,dz$ is defined over $\Q$.

With this notation, we have the following analogue
of \cite[Corollary 2.4]{CDO}.

\begin{proposition}\label{class}
Let $f$ be a meromorphic second-order modular form
of weight $2$ such that the local expansion of
$2\pi i f(z)\,dz$ with respect to $q$ 
and the chosen branch 
belongs to $\Q((q))\,dq$.
Then there are unique rational meromorphic modular forms of weight $2$, $f_0,f_1,\ldots,f_{2g}$, such that
\begin{equation}\label{classmer}
 f=f_0+\sum_{i=1}^{2g}f_i I_i.
\end{equation}
\end{proposition}
\begin{proof}
For each $\gamma\in\Gamma$, the difference
$I_i(\gamma z)-I_i(z)$ is constant. If $\gamma$ is parabolic fixing a cusp $\mathfrak a$, this constant is an integral multiple of
$2\pi i\Res_{\mathfrak a}(\omega_i)$ and hence vanishes,
since $\omega_i$ is of the second kind. Therefore, the map $\gamma \to I_i(\gamma z)-I_i(z)$ defines an element $c_i$ of the group $H_{\text{par}}^1(\Gamma, \mathbb C)$ of complex-valued homomorphisms on $\Gamma$
vanishing at parabolic elements. This induces a map $c: H_{\text{deR}}^1(X/\mathbb Q) \otimes_{\mathbb Q} \mathbb C\to H_{\text{par}}^1(\Gamma, \mathbb C)$ which is injective. Indeed, if 
$\sum_i \lambda_i c_i=0$, then $F(z):=\sum_i \lambda_i I_i(z)$ is $\Gamma$-invariant and hence induces a meromorphic function on $X_\Gamma$. By definition of $I_i$, we deduce $dF=\sum_i \lambda_i \omega_i$, which implies that $\sum_i \lambda_i \omega_i$ is exact and thus vanishing in $H_{\text{deR}}^1(X/\mathbb Q) \otimes_{\mathbb Q} \mathbb C$. By the linear independence of the cohomology classes
of the $\omega_i$ over $\C$, we deduce that
$\lambda_i=0$ for all $i$.

Since $\dim(H_{\text{deR}}^1(X/\mathbb Q) \otimes_\Q\C)=\dim(H_{\text{par}}^1(\Gamma, \mathbb C))=2g$, we deduce that $c$ is an isomorphism and hence $c_i$ form a basis of $H_{\text{par}}^1(\Gamma, \mathbb C)$.

By \eqref{transfR}, the map $\gamma\mapsto f|_{2}(\gamma-1)$ is additive and vanishes at parabolic elements. Since $\Gamma$ is finitely generated, this, in particular, implies that the image of the map spans a finite-dimensional subspace of the space of ordinary meromorphic modular forms of weight $2$.
Consequently, there are unique ordinary meromorphic forms $f_i$ such that
\[
 f|_{2}(\gamma-1)=\sum_i c_i(\gamma)f_i.
\]
Then, by the definition of $c_i(\gamma)$, $f_0:=f-\sum_i f_iI_i$ is ordinary meromorphic. 
To see that the decomposition is unique we can apply
$|_2(\gamma-1)$ to any two decompositions. Then the linear independence of the $c_i$ implies the uniqueness.

To show the rationality of the decomposition, set $\omega=2\pi i f(z)\,dz$ and choose a nonzero rational meromorphic differential \(\omega_0\) on \(X\). Then, from \eqref{classmer}, we obtain
\[
 F=F_0+\sum_i F_iI_i,
\]
for $F=\omega/\omega_0, \, F_i=2 \pi i f_i(z)dz/\omega_0 \in \mathbb C(X)$.
Since \(f\) is rational at \(b\), and since both \(\omega_0\) and \(I_i\) have rational Laurent expansions at $b$, we have
\(
F,I_i \in\mathbb Q((q)).
\)
To show that $F_i\in\Q(X)$, let $x_1,\ldots,x_\ell$
be field generators of $\Q(X)$ over $\Q$, so that
$\C(X)=\C(x_1,\ldots,x_\ell)$.
If $D$ is the ``common denominator" of $F_0, \dots F_{2g} \in \mathbb C(X)$, we obtain
\begin{equation}\label{denomcl}
 DF=\phi_0+\sum_{i=1}^{2g}\phi_iI_i,
\end{equation}
where $D,\phi_i$ belong to the complex
span of a finite set of elements of $\Q(X)$.
Let $U$ be the $\Q$-span of this set and let
$\{r_1,\ldots,r_M\}$ be a $\Q$-basis of $U$.
We can then write
\[
D=\sum_{j=1}^M d_jr_j,\qquad
\phi_i=\sum_{j=1}^M\phi_{ij}r_j,
\]
with $d_j,\phi_{ij}\in\C$.
Substituting into \eqref{denomcl} and comparing Laurent coefficients we obtain a homogeneous system of linear equations over \(\mathbb Q\) in the finitely many unknowns \(d_j,\phi_{ij}\). 
Its complex solution space is spanned over \(\mathbb C\) by rational solutions. Since there is a complex solution with $D\neq0$,
there must also be a rational solution with a nonzero denominator component.

If we denote the resulting rational functions by $\tilde D, \tilde \phi_i \in \mathbb Q(X)$ we obtain 
$$ \tilde D F=\tilde \phi_0+\sum_{i=1}^{2g} \tilde \phi_i I_i, \qquad 
\text{or $F=\frac{\tilde \phi_0}{\tilde D}+\sum_{i=1}^{2g} \frac{\tilde \phi_i}{\tilde D} I_i.$}
$$
By the uniqueness of the decomposition established in the first part of the proof, we obtain
\[
F_i=\frac{\tilde \phi_i}{\tilde D}
\in\mathbb Q(X).
\]
Upon multiplication by \(\omega_0\), we deduce the rationality of the decomposition.
\end{proof}

Before we state our next theorem, we recall that a non-Weierstrass point on a curve of genus $g$ is a point with Weierstrass gap sequence $1,\dots, g$. Equivalently, no nonzero holomorphic differential vanishes there to order at least $g$. 

Further, outside a finite set of primes, we denote
by $\bar X$, $\bar D$ and $\bar Q$ the reductions
modulo $p$ of a curve $X$, a rational divisor $D$
and a point $Q\in X(\Q_p)$, respectively, using fixed
integral equations and nonsingular affine charts.
At a point $Q$, choose an integral local coordinate
$u$ centred at $Q$ whose reduction is a local
parameter at $\bar Q$. 
Here ``integral local parameter $t$ centred at $Q$'' means a parameter of the form $t=c_1u+c_2u^2+\cdots,$ for some $c_i\in\Z_p,$ and $c_1\in\Z_p^\times.$

\begin{theorem}\label{thm:local}
Let $X=X_\Gamma/\mathbb Q$ be a connected smooth projective
modular curve of genus $g\ge1$ with two distinct
non-Weierstrass points $P_1,P_2\in X(\mathbb Q)$.

Fix $f\in R_2^{(2)}(\Gamma)$ admitting a decomposition
\eqref{classmer} with rational meromorphic modular
forms $f_0,f_1,\ldots,f_{2g}$ of weight $2$. Write $\rho,\beta_1,\ldots,\beta_{2g}$
for the rational differentials with pullbacks to $\mathbb H$ $2 \pi i f_0(z)dz, 2 \pi i f_1(z)dz,\ldots, 2 \pi i f_{2g}(z)dz$, respectively.
Let $E$ be an effective rational divisor bounding the poles
of $\beta_1,\ldots,\beta_{2g}$, and set
$B_f=2g-2+\deg E.$
Let $D$ be an effective rational divisor bounding the poles
of $\rho$, the $\beta_i$, and the $\omega_i$.

There exists a finite set of primes $S_f$, containing all $p \le \max \{2g, B_f+1\}$ with the following property.
For every $p\notin S_f$, every $Q\in X(\mathbb Q_p)$ whose
reduction modulo $p$ lies outside
$\operatorname{Supp}(\bar D)$, and every integral local
parameter $t$ centred at $Q$, we can define \\
i. $u_i(m) \in \mathbb Z_p$ such that $\omega_i=
\left(\sum_{m\ge1}u_i(m)t^{m-1}\right)dt$ \\
ii. $K_{i, Q} \in t\mathbb Q_p[[t]],
$ such that $dK_{i,Q}=\omega_i$ and $K_{i,Q}(0)=0.$ \\
iii. $a_n(f;Q,p,t) \in \mathbb Q_p$ such that 
\begin{equation}
    \label{a_n}
\rho+\sum_{i=1}^{2g}\beta_i K_{i,Q}=\left(\sum_{n\ge0}a_n(f;Q,p,t)t^n\right)dt
\end{equation}
and\\
iv.
$L_{f,Q,p,t}
=
\sum_{i=1}^{2g}\overline{u_i(p)}\,\bar\beta_i$ \\
such that 

(a) the coefficient \(a_0\) is \(p\)-integral, and
$v_p(a_n)\ge-\lfloor\log_p n\rfloor$, ($n\ge1$).
If $L_{f,Q,p,t}=0$ then $a_n\in\mathbb Z_p$ for $0\le n<2p$. If $L_{f,Q,p,t}\ne0$, the first index
\[
 n_p(f;Q,t)
   :=\min\{n\ge1:v_p(a_n)<0\}
\]
exists and satisfies
$ n_p(f;Q,t)
   =p+\operatorname{ord}_{\bar Q}(L_{f,Q,p,t}).
$
In this case,
\[
 p\le n_p(f;Q,t)\le p+B_f,
 \qquad
 v_p(a_{n_p(f;Q,t)})=-1.
\]

(b) If $\{f_1, \dots, f_{2g}\}$ is linearly independent over $\mathbb Q$, 
then \(L_{f,Q,p,t}\ne0\) for every permitted \(p,Q,t\). Thus
\[
p\le n_p(f;Q,t)\le p+B_f,
\qquad
v_p(a_{n_p(f;Q,t)})=-1.
\]
The exceptional set is independent of \(Q,t\), and the coefficient index. 
\end{theorem}

\begin{lemma}
\label{lem:rr}
Suppose $g \ge 1.$ Let $k$ be a perfect field of characteristic $p>2g$, let $Y/k$
be a connected smooth projective curve of genus $g \ge 1$, and let $P,Q\in Y(k)$
be distinct, with $P$ non-Weierstrass. 
Then, for any uniformiser $t$ at $Q$, the linear functional
$H^0(Y,\Omega_Y^1((g+1)P)) \rightarrow k$ such that
$$\left(\sum_{m\ge1}u_\eta(m)t^{m-1}\right)dt \longmapsto u_\eta(p)$$
is not identically zero.
\end{lemma}
\begin{proof}
Suppose the functional were zero. In particular, for each
holomorphic differential $\alpha$,
$\Res_Q(t^{-p}\alpha)=0$. Since $p>2g$, we can apply Lemma \ref{lem:principalparts} to $Y/k$, the local centre \(Q\in Y(k)\) and \(q=t\). We deduce that there is a rational function $h$ whose only pole is at $Q$, with principal part $t^{-p}$.

Since $d(t^{-p})=0$ in characteristic $p$, the differential $dh$
is holomorphic at $Q$ and hence everywhere on $Y$.
At $P$, choose a local parameter $s$. 
We have $\dim H^0(Y,\Omega_Y^1((g+1)P)) =2g$, by Riemann-Roch. 
Since the principal-part map has a $g$-dimensional
holomorphic kernel and the residue theorem excludes
the $s^{-1}ds$ term, its image is precisely the
$g$-dimensional space spanned by $s^{-2}ds,\ldots,s^{-(g+1)}ds.$ Hence
there are differentials $\eta_1, \dots, \eta_g \in H^0(Y,\Omega_Y^1((g+1)P))$ of the second kind with respective principal parts $s^{-2}ds, \dots s^{-g-1}ds$ at $P.$ If
$h=c_0+c_1s+c_2s^2+\cdots$ at $P$, the residue theorem gives
\[
 0=\Res_Q(h\eta_j)+\Res_P(h\eta_j)
   =u_{\eta_j}(p)+c_j=c_j\qquad(j=1, \dots, g).
\]
Hence $dh$ vanishes to order at least $g$ at $P$. Since $P$
is non-Weierstrass, $dh=0$. Now, since $k$ is perfect, we deduce, with \cite[Prop. II.2.11(a),(c)]{Sil} as in the proof of Lemma \ref{lem:nonvanishing}, that
$h=v^p$ for some $v\in k(Y)$. Then $v$ has exactly one simple pole, at $Q$, contradicting $g(Y) \ge 1$.
\end{proof}

\begin{proof}[Proof of Theorem~\ref{thm:local}]
Choose finitely many nonsingular affine charts on $X$, including charts covering its points at infinity, and rational
expressions for the fixed differentials on these charts. On the complement
of the support of $D$, refine the charts so that these expressions
are regular. We can exclude finitely
many primes so that the curve has good reduction, the differentials have the stated
pole bounds after reduction, $\deg\bar E=\deg E$, and the
reductions of $P_1,P_2$ are distinct and non-Weierstrass. 

In case (b), we can also arrange that the reductions modulo $p$ of $\beta_1,\ldots,\beta_{2g}$ are linearly independent.
Denote the resulting finite set by $S_0$.



After enlarging $S_0$, the chosen charts and their regular expressions remain valid after reduction and cover the complement of $\operatorname{Supp}(\bar D)$. At a permitted centre, the integral implicit-function theorem gives integral coordinate expansions in a local parameter. Substitution into the fixed regular expressions therefore gives integral coefficients. An integral change of parameter and its inverse preserve integrality. Since only finitely many charts and expressions are involved, the exceptional set is independent of $Q$, $t$, and the coefficient index.

In particular, for some $u_i(m),\,b_i(m),\,c_n \in\Z_p$ we can write
\begin{equation}\label{eq:proof-expansions}
 \omega_i
=\left(\sum_{m\ge1}u_i(m)t^{m-1}\right)dt, \quad 
 \beta_i=\left(\sum_{m\ge1}b_i(m)t^{m-1}\right)dt, \quad 
 \rho
   =\left(\sum_{n\ge0}c_nt^n\right)dt
\end{equation}
Put
 $\mathbf u_m=(u_1(m),\ldots,u_{2g}(m))^{\tr},
$ and $\mathbf b_m=(b_1(m),\ldots,b_{2g}(m))^{\tr}.$ A $K_{i, Q}$ as required in (ii) is
\[
 K_{i,Q}(t)=\sum_{m\ge1}\frac{u_i(m)}{m}t^m
 \in t\Q_p[[t]].
\]
Consequently the coefficients $a_n(f;Q,p,t)
$ defined by \eqref{a_n} are given by 
\begin{equation}\label{eq:proof-coeff}
 a_n(f;Q,p,t)
   =c_n+
     \sum_{\substack{r+s=n+1\\r,s\ge1}}
          \frac{\mathbf b_r^{\tr}\mathbf u_s}{s} \in \mathbb Q_p.
\end{equation}
for $n \ge 1$ and by $a_0=c_0\in\Z_p$. Hence every $a_n$ with $n<p$ is $p$-integral and, since $s\le n$, $
 v_p(a_n)\ge-\lfloor\log_p n\rfloor$.

For each non-Weierstrass point \(P=P_1\) or \(P_2\),
by \cite[Proposition (3.5.37) and Remark (3.5.38)]{SOW} we have that every second-kind cohomology class has a unique representative in \(H^0(X,\Omega_X^1((g+1)P))\). 
Fix a rational basis \(\eta_1,\ldots,\eta_{2g}\) of \(H^0(X,\Omega_X^1((g+1)P))\). Since 
$\omega_1,\ldots,\omega_{2g}$ also represent a basis of $H^1_{\text{dR}}(X/\mathbb Q)$
there exist an invertible rational matrix $A=(A_{ij})$ and rational
functions $h_i$ with
\begin{equation}\label{eq:comparison}
 \omega_i=\sum_{j=1}^{2g}A_{ij}\eta_j+dh_i.
\end{equation}
For each \(P=P_1,P_2\), fix such a basis \((\eta_j)\), matrix \(A\), and functions \(h_i\).
The only possible poles of $h_i$ are $P$ and a subset of the poles of the $\omega_i$. 

Enlarge $S_0$ to a finite set $S_f$ so that,
for both choices of $P$, the functions $h_i$
have $p$-integral Taylor expansions at every
integral centre whose reduction avoids their poles,
the reductions $\bar\eta_j$ form a basis of
$H^0(\bar X,\Omega_{\bar X}^1((g+1)\bar P))$,
and the entries of $A$ are $p$-integral with
$\det A$ a $p$-adic unit. To preserve the basis after reduction, choose a fixed rational
local parameter $s$ at $P$ and write
\[
 \eta_j=
 \left(\sum_{n\ge-g-1}a_{n,j}s^n\right)ds,
 \qquad a_{n,j}\in\mathbb Q,
 \qquad 1\le j\le2g.
\]
Since the only possible pole of $\eta_j$ is $P$, the residue
theorem gives $a_{-1,j}=0$.

Let $M$ be the $2g\times2g$ matrix whose $j$th column consists
of the coefficients $a_{n,j}$ with $n=-g-1,\ldots,-2,\quad 0,\ldots,g-1.$
We claim that $M$ is invertible. Indeed, suppose that
$M\boldsymbol\lambda=0$ and set
\[
 \eta=\sum_{j=1}^{2g}\lambda_j\eta_j.
\]
The rows indexed by $-g-1,\ldots,-2$, together with the
zero-residue condition, show that $\eta$ has no pole at $P$.
Since it has no other possible pole, it is holomorphic.
The rows indexed by $0,\ldots,g-1$ then show that $\eta$
vanishes to order at least $g$ at $P$. Because $P$ is
non-Weierstrass, this forces $\eta=0$. Indeed,
$L(gP)=\mathbb Q$, and Riemann--Roch shows that the space
of holomorphic differentials vanishing to order at least
$g$ at $P$ has dimension $\dim_{\mathbb Q}L(gP)-1=0$.
Since the $\eta_j$ form a basis, $\boldsymbol\lambda=0$.
Thus $\det M\ne0$.

After finitely many prime exclusions, $\bar s$ is a local
parameter at $\bar P$, the $\eta_j$ have integral Laurent
expansions in $s$, and their reductions belong to
\(
H^0\!\left(\bar X,\Omega_{\bar X}^1((g+1)\bar P)\right)
\). Exclude also the primes dividing the numerator
or denominator of $\det M$. The corresponding coefficient
matrix of the $\bar\eta_j$ is then $\bar M$, which is
invertible over $\mathbb F_p$.

Any linear relation among the $\bar\eta_j$ would therefore
give a vector in the kernel of $\bar M$, so all its
coefficients would vanish. Hence the $\bar\eta_j$ are
linearly independent. Since Riemann--Roch gives
$\dim_{\mathbb F_p}H^0\!\left(\bar X,\Omega_{\bar X}^1((g+1)\bar P)\right)=2g$, they form a basis of
$H^0\!\left(\bar X,\Omega_{\bar X}^1((g+1)\bar P)\right)$.
Include also all primes
$p\le\max\{2g,B_f+1\}$
in $S_f$. All these choices involve fixed rational data, so
$S_f$ remains independent of $Q$, $t$, and the coefficient index.

Fix $p\notin S_f$ and a centre $Q$ as in the statement of the theorem.
Since $\bar P_1\ne\bar P_2$, we may choose
$P$ among them so that $\bar P\ne\bar Q$.
 In the local expansion at
$Q$, the coefficient of $t^{p-1}dt$ in $dh_i$ is
$p \, a_{h_i}(p)$, which is zero modulo $p$.
Consequently, if $\mathbf v_p$ is the vector of the
$t^{p-1}dt$-coefficients of the $\eta_j$,
\begin{equation}\label{eq:vp}
 \overline{\mathbf u}_p=\overline A\,\overline{\mathbf v}_p
                 \ne0\quad\text{in }\Fp^{2g},
\end{equation}
by Lemma~\ref{lem:rr} applied to the reduced curve.

For $p\le n<2p$,
only the index $s=p$ in \eqref{eq:proof-coeff} can introduce a $p$-denominator.
The term $c_n$ is integral. Thus, for $0\le j<p$,
\begin{equation}\label{eq:proof-detect}
 p\,a_{p+j}(f;Q,p,t)
    \equiv
       \overline{\mathbf b}_{j+1}^{\tr}
       \overline{\mathbf u}_p
    \pmod p.
\end{equation}
By \eqref{eq:proof-expansions}, the right-hand side of \eqref{eq:proof-detect} is the coefficient of $t^jdt$ in $L_{f,Q,p,t}$. Thus, if $L_{f,Q,p,t}=0$, then for $p\le n<2p$,
\eqref{eq:proof-detect} gives $pa_n\equiv0\pmod p$.
Since $v_p(a_n)\ge-\lfloor\log_p n\rfloor=-1,$
this implies $a_n\in\mathbb Z_p$.
Since the coefficients with $n<p$ are integral, we have $a_n\in\mathbb Z_p$ for all $0\le n<2p$.

Suppose now that $L_{f,Q,p,t}\ne0$. Since $p \notin S_f$ and
$\bar Q\notin\operatorname{Supp}(\bar D)$, $L_{f,Q,p,t}$ is regular at $\bar Q$, and
its poles are bounded by $\bar E$. We have
\[
\begin{aligned}
 \Div(L_{f,Q,p,t})
  =\sum_{R\ {\rm zero}}\ord_R(L_{f,Q,p,t})R
    +\sum_{R\ {\rm pole}}\ord_R(L_{f,Q,p,t})R\ge \ord_{\bar Q}(L_{f,Q,p,t})\bar Q-\bar E.
\end{aligned}
\]
Taking degrees gives
$2g-2   \ge\ord_{\bar Q}(L_{f,Q,p,t})-\deg E.$
Hence
\[
 0\le d:=\ord_{\bar Q}(L_{f,Q,p,t})\le2g-2+\deg E=B_f<p.
\]
The first nonzero coefficient of $L_{f,Q,p,t}$ at $\bar Q$ is the
coefficient of $t^d dt$. Thus \eqref{eq:proof-detect} first
becomes nonzero at $j=d$. For $j<d$ it gives integrality
of $a_{p+j}$, since these coefficients have valuation at
least $-1$. At $j=d$ it gives
$v_p(a_{p+d})=-1$. All coefficients with index less than
$p$ are integral, so
\[
 n_p(f;Q,t)=p+\ord_{\bar Q}(L_{f,Q,p,t}),
 \qquad
 p\le n_p(f;Q,t)\le p+B_f,
 \qquad
 v_p(a_{n_p(f;Q,t)})=-1.
\]
This proves part~\textup{(a)}.

Finally, if $f_1,\ldots,f_{2g}$ are linearly independent over
$\Q$, then so are $\beta_1,\ldots,\beta_{2g}$. By the choice
of $S_0$, the $\bar\beta_i$ are linearly independent over
$\Fp$. Equation~\eqref{eq:vp} therefore implies
$L_{f,Q,p,t}\ne0$.
\end{proof}

\subsubsection{Applications}
\label{sec:107}
We apply Theorem~\ref{thm:local} to the genus $2$ curve \(
 X=X_0^+(107)=X_0(107)/\langle w_{107}\rangle,\) studied in 
\cite[Example~5.3]{BDMTV}. Here the corresponding group is
$\Gamma=\Gamma_0(107)^+:=\langle\Gamma_0(107),
 \left (\begin{smallmatrix}0&-1/\sqrt{107}\\\sqrt{107}&0\end{smallmatrix} \right ) \rangle.$ The curve $X$ has a model
\begin{equation}\label{eq:107}
 y^2=-3x^6-4x^5-2x^4+2x^3+5x^2+2x+1=:F(x)
\end{equation}
Fix the rational second-kind differential representatives
$
 \boldsymbol\omega
   =(\omega_1,\ldots,\omega_4)^{\mathsf T}$
of the de Rham basis that are used in Step (ii) of \cite[Example~5.3]{BDMTV} following \cite[Section 4.1]{BDMTV1}. They are regular on an open set containing the base point $b_0=(0, -1).$ 
The matrix in \cite[equation~(5.3)]{BDMTV} is
\begin{equation}\label{eq:Z107}
 Z_{107}=
 \begin{pmatrix}
 0&2/3&-2&4\\
 -2/3&0&4&2\\
 2&-4&0&0\\
 -4&-2&0&0
 \end{pmatrix},
 \qquad
 \det Z_{107}=400\ne0.
\end{equation}

The points $P_1=(0,1), P_2=(0,-1)$
are distinct rational non-Weierstrass points because the nonzero rational holomorphic differentials of $X$ have the form $(c_1+c_2x)dx/y$, $(c_1,c_2\in\mathbb Q)$ and hence can only have order $0$ or $1$ at $(0, \pm 1).$ 

Let $D$ be the effective divisor whose coefficient at each
point is the largest pole order of the $\omega_i$ there,
and set $B=2+\deg D$. Since $\omega_i$ are regular at the base point,  $b_0 \notin\operatorname{Supp}(D)$.

Let $p$ be a prime of good reduction of the chosen model and outside the finitely many primes excluded as above.
For every $Q\in X(\mathbb Q_p)$ with $\bar Q\notin\operatorname{Supp}(\bar D)$ and every integral local
parameter $t$ centred at $Q$, 
set
\begin{equation}\label{eq:107-local-series}
\boldsymbol\omega=\mathbf e_Q(t)\,dt,
 \qquad
 \mathbf K_Q(t)=\int_0^t\mathbf e_Q(s)\,ds, \qquad   \mathbf e_Q(t)^{\mathsf T}Z_{107}\mathbf K_Q(t)
   =\sum_{n\ge1}a_n(Q,p;t)t^n.
\end{equation}
Note that these are the coefficients appearing 
in \cite[equation~(4.19)]{BDMTV} with the constant term of the integral taken to be $0.$

With this notation we have
\begin{corollary}
\label{cor:107}
There is a finite set of primes $S$, containing 
the primes
of bad reduction of the chosen model and all primes
$p\le\max\{3,B+1\}$,
such that, for all $p\notin S$, every $Q\in X(\mathbb Q_p)$ with
$\bar Q \notin \operatorname{Supp}(\bar D)$, and every integral local
parameter $t$ centred at $Q$, 
\[
 n_p(Q;t)
   :=\min\{n\ge1:v_p(a_n(Q,p;t))<0\}
\]
exists and satisfies
$
 p\le n_p(Q;t)\le p+B$ and
$v_p(a_{n_p(Q;t)}(Q,p;t))=-1.
$
Moreover, for $n \ge 1$, we have 
$v_p(a_n(Q,p;t))\ge-\lfloor\log_p n\rfloor.$
Thus this valuation bound is attained at an index in
$[p,p+B]\subset[p,p^2)$, uniformly in $Q$ and $t$.

Enlarging $S$ if necessary, the conclusion applies
in particular to $Q=b_0=(0,-1)$ and $t=x$.
\end{corollary}

\begin{proof} Express $\omega_i$ as
$
 \omega_i=2\pi i\,h_i(z)\,dz,
 $
for ordinary meromorphic modular forms
$h_i$ of weight $2$ for $\Gamma$ with rational Fourier coefficients at $\infty$. For the normalisation in
Proposition \ref{class}, we take $b=\infty$ and $q=e^{2\pi iz}$.
Let $I_j$ be such that $dI_j=\omega_j$ with zero Laurent constant at
$\infty$ and set
\begin{equation}
    \label{Zdecomp}
 f(z)
   :=\sum_{i,j=1}^{4}(Z_{107})_{ij}h_i(z)I_j(z).
\end{equation}
For each $\gamma\in\Gamma$, the difference
$I_j(\gamma z)-I_j(z)$ is constant. If $\gamma$ is parabolic fixing a cusp $\mathfrak a$, this constant is an integral multiple of
$2\pi i\Res_{\mathfrak a}(\omega_j)$ and hence vanishes,
since $\omega_j$ is of the second kind. 
Since $\omega_i$ are rational of the second-kind, each $I_j$ has meromorphic Laurent expansions at the cusps and has rational Fourier coefficients at $\infty$. Consequently, $f\in R_2^{(2)}(\Gamma)$ and
\eqref{Zdecomp} gives a rational decomposition of
the form \eqref{classmer}.

From \eqref{Zdecomp} we deduce that the associated rational differentials in
Theorem~\ref{thm:local} are
\[
 \rho=0,\qquad
 \beta_j=\sum_{i=1}^{4}(Z_{107})_{ij}\omega_i,
 \, \, (1\le j\le4).
\]
Since $\det Z_{107}\ne0$ and the classes of the
$\omega_i$ form a de Rham basis, the $\beta_j$, and
hence the $f_j$, are linearly independent.
Their pole divisors are bounded by $D$, so we may
take $E=D$, giving
\[
 B_{f}=2g-2+\deg E=2+\deg D=B.
\]

At a centre $Q$ as in the statement of the corollary, the expression \eqref{a_n} becomes, in our case,
\[
 \sum_{j=1}^{4}\beta_jK_{j,Q}
   =\boldsymbol\omega^{\mathsf T}Z_{107}\mathbf K_Q
   =\left ( \sum_{n\ge1}a_n(Q,p;t)t^n \right ) dt
\]
for the coefficients $a_n(Q, p; t)$ of \eqref{eq:107-local-series}. Part~\textup{(b)} of
Theorem~\ref{thm:local} gives the first-index assertion,
and part~\textup{(a)} gives the valuation bound.

For the final assertion, since
$b_0 \notin\operatorname{Supp}(D)$, we may enlarge $S$
so that $\bar b_0 \notin\operatorname{Supp}(\bar D)$
for every $p\notin S$.
At $b_0$, $t=x$ is a rational local parameter because
the $y$-derivative of $y^2-F(x)$ at $b_0$ is $-2$.
For the same reason, its reduction $\bar t$ modulo $p$,
for $p>2$, is a local parameter at $\bar b_0$.
Thus $t=x$ is an integral local parameter at $b_0$,
and the conclusion applies to $Q=b_0=(0,-1)$ and $t=x$.
\end{proof}

A second corollary of Theorem \ref{thm:local} focuses on $b_0=(0,-1)$ and $t=x$.
Since $Q=b_0=(0,-1)$, $t=x$, $\omega_i$ and $Z_{107}$ are
all defined over $\mathbb Q$, the local expansions have coefficients in $\mathbb Q$. Consequently, for every
$p\notin S$, $a_n(b_0,p;x)=a_n(b_0)$, independent of $p.$

With this notation, set, for $m\ge1$,
\[
 D_{b_0}(m)
   :=\lcmop_{1\le n\le m}\den(a_n(b_0)),
\]
and let $D_{b_0}^{(S)}(m)$ be its part supported on primes
outside $S$:
\[
 D_{b_0}^{(S)}(m)
   :=\prod_{p\notin S}
       p^{\max\{0,\max_{1\le n\le m}(-v_p(a_n(b_0)))\}}.
\]
We then have,
\begin{corollary}
\label{cor:107-safe}
For every $m\ge1$,
\begin{equation}\label{eq:107-denominator-sandwich}
 \prod_{\substack{p\le m-B\\p\notin S}}p
 \ \mid\ D_{b_0}^{(S)}(m)
 \ \mid\ \lcmop(1,\ldots,m).
\end{equation}
Consequently,
\begin{equation}\label{eq:prime-to-S}
 \log D_{b_0}^{(S)}(m)
   =\log\lcmop(1,\ldots,m)+O(\sqrt m)
   \sim m.
\end{equation}
In particular, the full common denominator satisfies
\[
 \liminf_{m\to\infty}\frac{\log D_{b_0}(m)}{m}\ge1.
\]
\end{corollary}

\begin{proof}
For $p\notin S$, part~\textup{(a)} of
Theorem~\ref{thm:local} gives $v_p(a_n({b_0}))\ge-\lfloor\log_p n\rfloor.$
Thus the exponent of $p$ in $D_{b_0}^{(S)}(m)$ is at most
$\lfloor\log_p m\rfloor$, proving the upper divisibility
in \eqref{eq:107-denominator-sandwich}.

If $p\notin S$ and $p\le m-B$, then, by Corollary~\ref{cor:107}, there is an index
 $n_p({b_0};x)\le p+B\le m$
with $v_p(a_{n_p({b_0};x)}({b_0}))=-1$.
Hence $p$ divides $D_{b_0}^{(S)}(m)$, proving the lower
divisibility.

Now, recall the Chebyshev functions
\[
 \vartheta(m)=\sum_{p\le m}\log p,
 \qquad
 \psi(m)=\log\lcmop(1,\ldots,m).
\]
Taking logarithms in
\eqref{eq:107-denominator-sandwich} gives
$
 \vartheta(m-B)-O_S(1)
 \le \log D_{b_0}^{(S)}(m)
 \le \psi(m).
$
The estimates
$ \psi(m)-\vartheta(m)=O(\sqrt m)$, $\vartheta(m)-\vartheta(m-B)
     =O_{B}(\log m)$
and $\psi(m)\sim m$ therefore give \eqref{eq:prime-to-S}.
\end{proof}

\end{document}